\documentclass[12pt]{article}
\usepackage{eurosym}
\usepackage{amsfonts,amsmath, amssymb, amsthm}
\usepackage{mathtools}

\newcommand{\R}{\mathbb{R}}

\newcommand{\Z}{\mathbb{Z}}

\newcommand{\N}{\mathbb{N}}

\providecommand{\R}{\mathbb{R}}
\providecommand{\Z}{\mathbb{Z}}
\providecommand{\N}{\mathbb{N}}
\providecommand{\Sph}{\mathbb{S}^{n-1}}
\providecommand{\norm}[1]{\lVert #1\rVert}
\providecommand{\abs}[1]{\lvert #1\rvert}
\providecommand{\ft}[1]{\widehat{#1}}
\newtheorem{thm}{Theorem}[section]
\theoremstyle{definition}
\newtheorem{defn}{Definition}[section]
\newtheorem{lem}{Lemma}[section]
\newtheorem{prop}{Proposition}[section]
\newtheorem{cor}{Corollary}[section]
\newtheorem{rem}{Remark}[section]
\numberwithin{equation}{section}

 \usepackage{authblk}
\author[1]{Laith Hawawsheh}
\author[2]{Ahmad Al-Salman}
\author[3]{Yibiao Pan\thanks{Corresponding author. Email: \texttt{yibiao@pitt.edu.}}}

\affil[1]{\small School of Computing, German Jordanian University, Amman, Jordan\\
	Email: \texttt{Laith.hawawsheh@gju.edu.jo}}

\affil[2]{\small Department of Mathematics, Yarmouk University, Irbid, Jordan\\
	Email: \texttt{alsalman@yu.edu.jo}}

\affil[3]{\small Department of Mathematics, University of Pittsburgh, USA\\
Email: \texttt{yibiao@pitt.edu}}

\allowdisplaybreaks

\begin{document}

\title{Sharp $L^{p}$ Ranges for Singular Integrals with Rough Radial Factors}
\date{\empty }
\maketitle
\let\thefootnote\relax\footnote{\hspace{-0.25in}\textit{2020 Mathematics
Subject Classification:} Primary 42B20; Secondary 42B15, 42B25. \newline
}
\begin{abstract}
\sloppy
We study the $L^p$ boundedness of singular integral operators with kernels of the form
$\Omega(y/|y|)\,h(|y|)\,|y|^{-n}$, where $\Omega\in H^1(\mathbb S^{n-1})$ has mean zero and $h$ belongs to
$\Delta_\gamma$ for some $\gamma>1$, that is, $\sup_{R>0}\frac1R\int_0^R|h(t)|^\gamma\,dt<\infty$.
Such operators are bounded on $L^p(\mathbb R^n)$ whenever $|1/p-1/2|<\min\{1/2,1/\gamma'\}$, and we show that this range of $p$
is sharp up to the endpoints. Precisely, for $1\le\gamma<2$ and $1<p<\infty$ with $|1/p-1/2|>1/\gamma'$, we construct
$h\in\Delta_\gamma$ and $\Omega\in H^1(\mathbb S^1)$ with mean zero for which the operator is unbounded on $L^p(\mathbb R^2)$.
We also prove $L^p$ boundedness, in the same range of $p$, for singular integrals along homogeneous mappings
$\Phi(ty)=\delta_t\Phi(y)$ with real-analytic $\Phi|_{\mathbb S^{n-1}}$. For  the corresponding maximal truncated operator, we establish its $L^p$ boundedness for all $1<p<\infty$ when $h\in\bigcap_{1<\gamma<\infty}\Delta_\gamma$.
These results extend earlier work of Fan and Pan on polynomial mappings and of Cheng on homogeneous mappings, 
and they correct the range claimed in the literature for operators along homogeneous mappings.
\end{abstract}

\section{Introduction}

Let $\mathbb{S}^{n-1},\,n\geq 2,$ denote the unit sphere in Euclidean space $%
\mathbb{R}^{n}$, equipped with the normalized induced Lebesgue measure $%
d\sigma $. We write $y'=y/\abs y$ for $y \in \mathbb{R}^{n}\backslash\{0\}$.
For a measurable function $h:\mathbb{R}_{+}\rightarrow \mathbb{R}$%
, where $\mathbb{R}_{+}=(0,\infty )$, and a function $\Omega \in L^{1}(%
\mathbb{S}^{n-1})$ satisfying the cancellation condition 
\begin{equation}
\int_{\mathbb{S}^{n-1}}\Omega (y')d\sigma (y')=0,
\label{cancellation}
\end{equation}%
we let $K_{\Omega ,h}:\mathbb{R}^{n}\backslash \{0\}\rightarrow \mathbb{R}$
be the singular kernel given by 
\begin{equation}
K_{\Omega ,h}(y)=\frac{\Omega (y')}{\left\vert y\right\vert ^{n}}%
h(\left\vert y\right\vert ).  \label{sing-ker}
\end{equation}%
For $\Omega $ and $h$ as above, we define the singular integral operator $%
T_{\Omega ,h}$ by 
\begin{equation}
T_{\Omega ,h}(f)(x)=\text{p.v.}\int\limits_{\mathbb{R}^{n}}f(x-y)K_{\Omega
,h}(y) \, dy  \label{sing}
\end{equation}%
initially for$\ f\in \mathcal{S}(\mathbb{R}^{n})$, the Schwartz class. When $%
h=1$, the corresponding operator $T_{\Omega ,1}$, denoted by $T_{\Omega }$,
is the classical Calder\'{o}n-Zygmund singular integral operator introduced
in the seminal papers \cite{CZ52} and \cite{CZ56}. Calder\'{o}n and Zygmund
showed that the operator $T_{\Omega }$ is bounded on $L^{p}(\mathbb{R}^{n})$
for all $1<p<\infty $, provided that either $\Omega \in L^{1}(\mathbb{S}%
^{n-1})$ is odd or $\Omega \in L\log ^{+}L(\mathbb{S}^{n-1})$ is even, where 
$\Omega \in L\log ^{+}L(\mathbb{S}^{n-1})$ means that $\left\vert \Omega
\right\vert \log \left( 2+\left\vert \Omega \right\vert \right) \in L^{1}(%
\mathbb{S}^{n-1})$. Furthermore, they showed that the condition $\Omega \in $
$L\log ^{+}L(\mathbb{S}^{n-1})$ can not be replaced by $\Omega \in $ $%
L\left( \log L\right) ^{1-\varepsilon }(\mathbb{S}^{n-1})$ for any $%
\varepsilon >0$. Subsequently, Connett \cite{CONT} and Ricci and Weiss \cite%
{RECI HARDY} independently proved that $T_{\Omega }$ is bounded on $L^{p}$ for all $%
1<p<\infty $, provided that $\Omega \in H^{1}(\mathbb{S}^{n-1})$, the Hardy
space on $\mathbb{S}^{n-1}$, which properly contains $L\log ^{+}L(\mathbb{S}%
^{n-1})$.

In \cite{FEF79}, Fefferman introduced and studied the operator $T_{\Omega
,h} $. He proved that $T_{\Omega ,h}$ is bounded on $L^{p}$ for all $%
1<p<\infty $, provided that $h\in L^{\infty }(\mathbb{R}_{+})$ and that $%
\Omega \in Lip_{\alpha }(\mathbb{S}^{n-1})$ for some $\alpha >0$.
Subsequently, J. Namazi \cite{NAMAZI} improved Fefferman's result by
weakening the assumption $\Omega \in Lip_{\alpha }(\mathbb{S}^{n-1})$ to $%
\Omega \in L^{q}(\mathbb{S}^{n-1})$ for some $q>1$. In the same year 1986,
Duoandikoetxea and Rubio de Francia substantially extended Namazi's result
by establishing the $L^{p}$ boundedness of $T_{\Omega ,h}$ under a
considerably weaker assumption on the radial factor $h$. More precisely,
they proved that $T_{\Omega ,h}$ is bounded on $L^{p}$ for all $1<p<\infty $%
, provided that $\Omega \in L^{q}(\mathbb{S}^{n-1})$ for some $q>1$ and that 
$h$ satisfies the integrability condition 
\begin{equation}
\sup_{R>0}\frac{1}{R}\int\limits_{0}^{R}\left\vert h(t)\right\vert
^{2}dt<\infty .  \label{h-sq}
\end{equation}%
In \cite{Fan1996}, Fan established the $L^{2}(\mathbb{R}^{n})$ boundedness
of $T_{\Omega ,h}$ under considerably weaker assumptions on both the kernel
function $\Omega $ and the radial factor $h$. In fact, he showed that the
operator $T_{\Omega ,h}$ is bounded on $L^{2}(\mathbb{R}^{n}),$ provided
that $\Omega \in H^{1}(\mathbb{S}^{n-1})$ and that $h$ satisfies the
integrability condition 
\begin{equation}
\|h\|^\gamma_{\Delta _{\gamma }} :=\sup_{R>0}\frac{1}{R}\int\limits_{0}^{R}\left\vert h(t)\right\vert ^{\gamma
}dt<\infty ,  \label{Delta Gama}
\end{equation}%
for some $\gamma >1$. For $\gamma >1$, we let $\Delta _{\gamma }$ denote the
class of all measurable functions on $\mathbb{R}_{+}$ satisfying (\ref{Delta
Gama}). It is then easy to see that 
\begin{equation*}
L^{\infty }(\mathbb{R}_{+})=\Delta _{\infty }\subsetneq \Delta _{\gamma
_{2}}\subsetneq \Delta _{\gamma _{1}}
\end{equation*}%
whenever $\gamma _{1}<\gamma _{2}$.

In their  paper \cite{FP SUB}, Fan and Pan extended Fan's result
in \cite{Fan1996} by establishing the $L^{p}(\mathbb{R}^{n})$ boundedness of 
$T_{\Omega ,h}$ for certain values of $p\neq 2$, under the same assumptions
that $\Omega \in H^{1}(\mathbb{S}^{n-1})$ and $h\in \Delta _{\gamma }$ for
some $\gamma >1$. In fact, they proved the following theorem:\medskip

\noindent \textbf{Theorem A}. \textit{Let }$T_{\Omega ,h}$\textit{\ be given
by (\ref{sing})}. \textit{Suppose} $\Omega \in H^{1}(\mathbb{S}^{n-1})$ and $%
h\in \Delta _{\gamma }$ for some $\gamma >1. \, $\textit{Then for} $\left\vert
1/p-1/2\right\vert <\min \{1/2,1/\gamma ^{\prime }\}$, \textit{there exists
a constant }$C_{p}>0$ \textit{such that}%
\begin{equation}
\left\Vert T_{\Omega ,h}(f)\right\Vert _{L^{p}(\mathbb{R}^{n})}\leq
C_{p}\left\Vert \Omega \right\Vert _{H^{1}(\mathbb{S}^{n-1})}\left\Vert
f\right\Vert _{L^{p}(\mathbb{R}^{n})}  \label{H1-boundedness}
\end{equation}%
for $f\in $ $L^{p}(\mathbb{R}^{n})$.$\medskip $

It is easy to see that when $\gamma =2$, the condition $\left\vert
1/p-1/2\right\vert <\min \{1/2,1/\gamma ^{\prime }\}$ reduces to the full
range $1<p<\infty $. However, for general $\gamma $, the question of whether 
$T_{\Omega ,h}$ remains bounded on $L^{p}$ for some $p$ satisfying $%
\left\vert 1/p-1/2\right\vert \geq \min \{1/2,1/\gamma ^{\prime }\}$ was
left open. This question has subsequently attracted considerable attention;
see, for example,  \cite{alq-pan-rev}, \cite{AlqAls-Turk}, \cite%
{Liu-wou-2014}, \cite{LIU-TOHOKO}, \cite{Zhang-liu}, among others. When $%
\Omega $ satisfies the stronger assumption that $\Omega \in L^{q}(\mathbb{S}%
^{n-1})$ for some $q>1$, Fan and Pan proved in \cite{FP SUB} that $T_{\Omega
,h}$ is bounded on $L^{p}$ for all $1<p<\infty $, provided that $h\in \Delta
_{\gamma }$ for some $\gamma >1$. Subsequently, Al-Salman and Pan \cite%
{alslondon} substantially improved Fan and Pan's result in \cite{FP SUB} by
establishing the $L^{p}$ boundedness of $T_{\Omega ,h}$ for the full range
 $1<p<\infty $, under the assumption that \ $\Omega \in L\log ^{+}L(%
\mathbb{S}^{n-1})$ and the same condition $h\in \Delta _{\gamma }$ for some $%
\gamma >1$. However, the question of whether the same conclusion holds under
the weaker assumption $\Omega \in H^{1}(\mathbb{S}^{n-1})$ has remained open
ever since. In this paper, we shall attack the above problem and show that
the range $\left\vert 1/p-1/2\right\vert <\min \{1/2,1/\gamma ^{\prime }\}$
is sharp. Our main result is the following:\medskip 

\noindent \textbf{Main Theorem}. \textit{Assume that }$1\leq \gamma <2$%
\textit{\ and }$1<p<2$\textit{. Let}%
\begin{equation}
\delta =\frac{1}{\gamma }+\frac{1}{p}-\frac{3}{2}=\left( \frac{1}{p}-\frac{1%
}{2}\right) -\frac{1}{\gamma ^{\prime }}>0.  \label{eq:1.1}
\end{equation}%
\textit{Then there exist real-valued functions} $b\in \Delta _{\gamma }$ 
\textit{and }$\Omega \in H^{1}(\mathbb{S}^{1})$, \textit{with }$\Omega $ 
\textit{satisfying the cancellation condition (\ref{cancellation}) such that 
}$\Vert b\Vert _{\Delta _{\gamma }}\leq 1$ and $\Vert \Omega \Vert _{H^{1}(%
\mathbb{S}^{1})}\leq 1,$\textit{\ but }$T_{\Omega, b}$\textit{\ is not
bounded on }$L^{p}(\mathbb{R}^{2})$\textit{. More precisely, for every }$A>0$%
\textit{, there exists }$f_{A}\in C_{c}^{\infty }(\mathbb{R}^{2})$\textit{\
such that} 
\begin{equation*}
\Vert T_{\Omega, b}f_{A}\Vert _{L^{p}(\mathbb{R}^{2})}>A\Vert f_{A}\Vert
_{L^{p}(\mathbb{R}^{2})}.
\end{equation*}

We wish to point out that the $L^p$ range in the presence of the factor $h$ has been the subject of some discrepancy in the
literature, as noted in \cite{Zhang-liu}, and our results clarify it. The question arose in \cite{LMW}, which aimed to extend
the work on singular integrals along homogeneous mappings in \cite{Cheng} by incorporating an $h$ factor.
In Section~\ref{sec:hom} we establish $L^p$ boundedness for these operators for $p$ in the range
$\abs{1/p-1/2}<\min\{1/2,1/\gamma'\}$, which, by the Main Theorem above, is sharp up to the endpoints.
By a well-known procedure, our results (Theorems~\ref{thm:main} and \ref{thm:max}) can be viewed as extensions of the
corresponding results in \cite{FP SUB} concerning polynomial mappings.

The remainder of this paper is organized as follows. In Section 2,  we
recall some fundamental properties of Hardy space. In Section 3, we
introduce certain sequences of parameters and construct special arcs on the
unit circle that serve as building blocks for the construction of the
angular function $\Omega $. \ Section 4 is devoted to the construction of
the kernel function $\Omega $, Section 5 focuses on the construction of the
function $h$. In Section 6, we introduce the test functions $f_{A}$. Section
7 establishes a Khintchine-type estimate, which plays a crucial role in
proving the unboundedness of the corresponding $L^{p}$ estimates in
Section 8. In Section 9, we complete the proof of the main theorem. 
Section~\ref{sec:hom} contains our $L^p$ boundedness results for singular integrals along homogeneous mappings with an $h$ factor.  

\section{Hardy Space}

The aim of this section is to review the definition of Hardy space $H^{1}(%
\mathbb{S}^{n-1})$. A function $a(\cdot )$ on $\mathbb{S}^{n-1}$ is called a
regular atom if there exist $\xi \in \mathbb{S}^{n-1}$ and $\rho >0$ such
that 
\begin{align}
\operatorname{supp}(a)& \subset \mathbb{S}^{n-1}\cap B(\xi ,\rho ),  \label{eq:0.1}
\\
\Vert a\Vert _{\infty }& \leq \frac{1}{\rho ^{n-1}},  \label{eq:0.2} \\
\int_{\mathbb{S}^{n-1}}a(y)\,d\sigma (y)& =0.  \label{eq:0.3}
\end{align}%
Here, $B(\xi ,\rho )$ is the ball in $\mathbb{R}^{n}$ with center $\xi $ and
radius $\rho $. \ A function $a(\cdot )$ on $\mathbb{S}^{n-1}$ is called an
exceptional atom if $a\in L^{\infty }(\mathbb{S}^{n-1})$ and $\Vert a\Vert
_{\infty }\leq 1.$ Functions in $H^{1}(\mathbb{S}^{n-1})$ enjoy the
following atomic decomposition:\medskip\ 

\noindent \textbf{Lemma 2.1}. \textit{A function }$f$\textit{\ belongs to} $%
H^{1}(\mathbb{S}^{n-1})$ \textit{if and only if} 
\begin{equation*}
f=\sum_{j=1}^{\infty }\lambda _{j}a_{j},
\end{equation*}%
\textit{where} $\lambda _{j}\in \mathbb{C}$, 
\begin{equation*}
\sum_{j=1}^{\infty }|\lambda _{j}|<\infty ,
\end{equation*}%
\textit{and each }$a_{j}$\textit{\ is either a regular atom or an
exceptional atom. Moreover, the }$H^{1}(\mathbb{S}^{n-1})$ \textit{norm is
given by} 
\begin{equation*}
\Vert f\Vert _{H^{1}(\mathbb{S}^{n-1})}=\inf \left\{ \sum_{j=1}^{\infty
}|\lambda _{j}|:f=\sum_{j=1}^{\infty }\lambda _{j}a_{j}\right\} ,
\end{equation*}%
\textit{where the infimum is taken over all such representations of }$f$%
\textit{. }\medskip

By the definition of the atomic $H^{1}(\mathbb{S}^{n-1})$ norm, every
regular or exceptional atom $a$ satisfies $\Vert a\Vert _{H^{1}(\mathbb{S}%
^{n-1})}\leq 1$. Indeed, the one-term representation $a=1\cdot a$ is an
admissible atomic representation.

Throughout the rest of this paper, we shall concentrate on the Hardy space
on the unit circle $\mathbb{S}^{1}$. We notice that if $a$ is a regular
atom associated with $\xi \in \mathbb{S}^{1}$ and $\rho >0$, then it has a
uniform $L^{1}$ norm. In fact, 
\begin{equation*}
\Vert a\Vert _{L^{1}(\mathbb{S}^{1})}\leq \rho ^{-1}\,\sigma \bigl(\mathbb{S}%
^{1}\cap B(\xi ,\rho )\bigr).
\end{equation*}%
Thus, for $0<\rho \leq 2$, we have 
\begin{equation*}
\sigma \bigl(\mathbb{S}^{1}\cap B(\xi ,\rho )\bigr)=4\arcsin \!\left( \frac{%
\rho }{2}\right) ,
\end{equation*}%
and hence 
\begin{equation*}
\Vert a\Vert _{L^{1}(\mathbb{S}^{1})}\leq \frac{4}{\rho }\arcsin \!\left( 
\frac{\rho }{2}\right) \leq \pi .
\end{equation*}%
On the other hand, if $\rho \geq 2$, we observe that 
\begin{equation*}
\Vert a\Vert _{L^{1}(\mathbb{S}^{1})}\leq \frac{2\pi }{\rho }\leq \pi .
\end{equation*}%
Thus every regular atom satisfies $\Vert a\Vert _{L^{1}(\mathbb{S}^{1})}\leq
\pi $. If $a$ is an exceptional atom, then 
\begin{equation*}
\Vert a\Vert _{L^{1}(\mathbb{S}^{1})}\leq \sigma (\mathbb{S}^{1})\Vert
a\Vert _{\infty }\leq 2\pi .
\end{equation*}%
Consequently, every regular or exceptional atom satisfies 
\begin{equation*}
\Vert a\Vert _{L^{1}(\mathbb{S}^{1})}\leq 2\pi .
\end{equation*}%
Thus, every regular or exceptional atom satisfies 
\begin{equation}
\Vert a\Vert _{H^{1}(\mathbb{S}^{1})}\leq 2\pi ,  \label{eq:0.4}
\end{equation}%
where in fact the stronger bound $\Vert a\Vert _{H^{1}(\mathbb{S}^{1})}\leq
1 $ holds. Moreover, if 
\begin{equation*}
f=\sum_{j=1}^{\infty }\lambda _{j}a_{j}
\end{equation*}%
is any atomic representation of $f$, then 
\begin{equation*}
\Vert f\Vert _{L^{1}(\mathbb{S}^{1})}\leq \sum_{j=1}^{\infty }|\lambda
_{j}|\,\Vert a_{j}\Vert _{L^{1}(\mathbb{S}^{1})}\leq 2\pi \sum_{j=1}^{\infty
}|\lambda _{j}|.
\end{equation*}%
Taking the infimum over all atomic representations of $f$ gives 
\begin{equation}
\Vert f\Vert _{L^{1}(\mathbb{S}^{1})}\leq 2\pi \Vert f\Vert _{H^{1}(\mathbb{S%
}^{1})}.  \label{eq:0.5}
\end{equation}

\section{Basic parameter sequences and circular arcs}

Let $\delta $ and $\gamma $ be as in the statement of the Main theorem.
Choose an integer $q\geq 2$ such that 
\begin{equation}
q\delta >\frac{1}{\gamma }.  \label{eq:2.1}
\end{equation}%
\qquad For every integer $\nu \geq 1$, define 
\begin{equation}
c_{\nu }=\frac{2^{-\nu }}{2\pi },\qquad m_{\nu }=2^{q^{\nu }},\qquad w_{\nu
}=\frac{1}{100m_{\nu }}.  \label{eq:2.2}
\end{equation}%
Thus $m_{\nu }$ is a positive integer and the sequence $\{m_{\nu }\}_{\nu
\geq 1}$ is strictly increasing. We have the following lemma:\medskip

\noindent \textbf{Lemma 3.1}. \textit{The sequences defined in \eqref{eq:2.2}
satisfy} 
\begin{equation}
2\pi \sum_{\nu =1}^{\infty }c_{\nu }=1,\qquad c_{\nu }m_{\nu }^{\delta
}\longrightarrow \infty ,\qquad \frac{\displaystyle\sum_{\mu =1}^{\nu
-1}m_{\mu }^{1/\gamma }}{c_{\nu }m_{\nu }^{\delta }}\longrightarrow 0\quad 
\text{as }\nu \rightarrow \infty .  \label{eq:2.3}
\end{equation}

\begin{proof} We need only to prove the last assertion in %
\eqref{eq:2.3}. Since $m_{\mu }\leq m_{\nu -1}$ whenever $1\leq \mu <\nu $,
we have 
\begin{equation*}
\sum_{\mu =1}^{\nu -1}m_{\mu }^{1/\gamma }\leq \nu m_{\nu -1}^{1/\gamma
}=\nu 2^{q^{\nu -1}/\gamma }.
\end{equation*}%
It follows from \eqref{eq:2.1} that, for all sufficiently large $\nu $, we
have 
\begin{align*}
\frac{\displaystyle\sum_{\mu =1}^{\nu -1}m_{\mu }^{1/\gamma }}{c_{\nu
}m_{\nu }^{\delta }}& \leq 2\pi \nu 2^{\nu +q^{\nu -1}/\gamma -\delta q^{\nu
}} \\
& =2\pi \nu 2^{\nu -q^{\nu -1}\left( q\delta -\frac{1}{\gamma }\right) } \\
& \leq 2\pi \nu 2^{-\nu }
\end{align*}%
which tends to zero as $\nu \rightarrow \infty $.
\end{proof}

We now construct certain arcs on the unit circle $\mathbb{S}^{1}$ that will
be used in the construction of the kernel function $\Omega .$ For every
integer $\nu \geq 1$, set 
\begin{equation}
\beta _{\nu }=2^{-\nu },\qquad e_{\nu }=(\sin \beta _{\nu },\cos \beta _{\nu
}),\qquad v_{\nu }=(\cos \beta _{\nu },-\sin \beta _{\nu }).  \label{eq:3.1}
\end{equation}%
Thus $\{v_{\nu },e_{\nu }\}$ forms an orthonormal basis of $\mathbb{R}^{2}$.
Define the arcs 
\begin{equation}
A_{\nu }=\left\{ (\sin \phi ,\cos \phi )\in \mathbb{S}^{1}:|\phi
-\beta _{\nu }|<2^{-\nu -6}\right\} .  \label{arc-Anu}
\end{equation}%
Then, we have the following:\medskip \medskip

\noindent \textbf{Lemma 3.2}. \textit{The arcs }$A_{1},A_{2},\ldots $\textit{%
\ are pairwise disjoint. Moreover, for every fixed} $\nu \geq 1$, \textit{we
have} 
\begin{equation}
|\theta \cdot v_{\nu }|\geq 2^{-\nu -3}  \label{eq:3.2}
\end{equation}%
\textit{for }$\theta \in A_{\mu },\ \mu \neq \nu .\medskip $

\begin{proof} Suppose that $\mu >\nu $. Since 
\begin{equation*}
\beta _{\nu }-\beta _{\mu }=2^{-\nu }-2^{-\mu }\geq 2^{-\nu -1},
\end{equation*}%
while 
\begin{equation*}
2^{-\nu -6}+2^{-\mu -6}<2^{-\nu -1},
\end{equation*}%
we immediately conclude that the arcs $A_{\nu }$ and $A_{\mu }$ are disjoint.

Next, for fixed $\nu $, let $\mu \neq \nu $, and write $\theta =(\sin \phi
,\cos \phi )\in A_{\mu }.$ If $\mu >\nu $, then 
\begin{equation*}
|\phi -\beta _{\nu }|\geq \beta _{\nu }-\beta _{\mu }-|\phi -\beta _{\mu
}|>2^{-\nu -1}-2^{-\mu -6}>2^{-\nu -2}.
\end{equation*}%
If $\mu <\nu $, then similarly we obtain 
\begin{equation*}
|\phi -\beta _{\nu }|>2^{-\mu -1}-2^{-\mu -6}>2^{-\mu -2}\geq 2^{-\nu -1}.
\end{equation*}%
In either case, we observe that 
\begin{equation*}
|\phi -\beta _{\nu }|>2^{-\nu -2}.
\end{equation*}%
Observing that all angles under consideration have absolute value less
than $1$ and recalling that 
\begin{equation*}
|\sin t|\geq \frac{|t|}{2},\qquad |t|\leq 1,
\end{equation*}%
we obtain 
\begin{equation*}
|\theta \cdot v_{\nu }|=|\sin (\phi -\beta _{\nu })|\geq 2^{-\nu -3}.
\end{equation*}%
This proves \eqref{eq:3.2}.
\end{proof}

Next, we have the following lemma:\medskip

\noindent \textbf{Lemma 3.3}. \textit{There exists a sequence of integers }$%
L_{\nu }$\textit{, }$\nu \geq 1$\textit{\ that satisfies}%
\begin{eqnarray}
L_{\nu } &\geq &m_{\nu }+30,  \label{con-1} \\
2^{-L_{\nu }-4} &\leq &\min \{2^{-\nu -10},w_{\nu }\},  \label{con-2} \\
2^{L_{\nu }-m_{\nu }} &>&\max \left\{ 2^{\nu +5},\,32R_{\nu -1},\,2^{\nu
+2}\sum_{\mu =1}^{\nu -1}R_{\mu }\right\} .  \label{eq:3.4}
\end{eqnarray}%
\textit{where }%
\begin{equation}
\varepsilon _{\nu }=2^{-L_{\nu }-4},\qquad R_{\nu ,j}=2^{L_{\nu }-j},\qquad
n_{\nu ,j}=2^{j},\qquad 1\leq j\leq m_{\nu },  \label{eq:3.3}
\end{equation}%
\textit{and }$R_{\nu }=R_{\nu ,1}$. \textit{Moreover,} 
\begin{equation}
n_{\nu ,j}R_{\nu ,j}\varepsilon _{\nu }=\frac{1}{16},\qquad R_{\nu
}\varepsilon _{\nu }=\frac{1}{32}.  \label{eq:3.5}
\end{equation}%
\medskip

\begin{proof} We shall construct the involved sequences inductively. For
the initial step, choose $L_{1}$ sufficiently large so that 
\begin{equation*}
L_{1}\geq m_{1}+30
\end{equation*}%
and 
\begin{equation*}
2^{-L_{1}-4}\leq \min \{2^{-11},w_{1}\}.
\end{equation*}%
Having chosen $L_{1}$, define $\varepsilon _{1}$, $R_{1,j}$, and $R_{1}$ as
in \eqref{eq:3.3}. Now let $\nu \geq 2$, and suppose that $L_{1},\ldots
,L_{\nu -1}$ have already been chosen. Then $R_{1},\ldots ,R_{\nu -1}$ are
fixed. Choose $L_{\nu }$ sufficiently large so that \eqref{con-1},
\eqref{con-2}, and \eqref{eq:3.4} hold. Having chosen $L_{\nu }$, define 
$\varepsilon _{\nu }$, $R_{\nu ,j}$, and $R_{\nu }$ as in \eqref{eq:3.3}.
Finally, \eqref{eq:3.5} follows from \eqref{eq:3.3}.
\end{proof}

As a consequence of Lemma 3.3, we have the following estimates:\medskip

\noindent \textbf{Corollary 3.4}. \textit{Let }$R_{\nu }$\textit{\ and }$%
\varepsilon _{\nu }$\textit{\ be as in Lemma 3.3. Then }%
\begin{equation}
0\leq r\left( 1-\sqrt{1-u^{2}}\right) <\frac{w_{\nu }}{4}\qquad \left(
0<r\leq \frac{65}{64}R_{\nu },\ |u|\leq \varepsilon _{\nu }\right) .
\label{eq:3.6}
\end{equation}

\begin{proof} Notice that if 
\begin{equation*}
|u|\leq \varepsilon _{\nu },\qquad 0<r\leq \frac{65}{64}R_{\nu },
\end{equation*}%
then 
\begin{equation*}
0\leq 1-\sqrt{1-u^{2}}\leq u^{2}.
\end{equation*}%
Hence, by \eqref{eq:3.5} and the bound $\varepsilon _{\nu }\leq w_{\nu }$
in \eqref{con-2}, we obtain 
\begin{equation*}
r\left( 1-\sqrt{1-u^{2}}\right) \leq \frac{65}{64}R_{\nu }\varepsilon _{\nu
}^{2}=\frac{65}{2048}\varepsilon _{\nu }<\frac{w_{\nu }}{4};
\end{equation*}%
which implies (\ref{eq:3.6}).
\end{proof}

\section{Angular kernel construction}

This section is devoted to the construction of the angular function that
will be used throughout the proof of the main theorem. For every $\nu \geq 1$%
, define 
\begin{equation}
a_{\nu }(\theta )=\frac{\theta \cdot e_{\nu }}{4\varepsilon _{\nu }}\operatorname{sgn}(\theta \cdot v_{\nu })\mathbf{1}_{C_{\nu }}(\theta )  \label{eq:4.1}
\end{equation}%
where $C_{\nu }$ is the $\mathbb{S}^{1}$ patch%
\begin{equation}
C_{\nu }=\left\{ \theta \in \mathbb{S}^{1}:\theta \cdot e_{\nu }>0,\ |\theta
\cdot v_{\nu }|<\varepsilon _{\nu }\right\} .  \label{Cnu}
\end{equation}%
Here and below $\operatorname{sgn}(0)=0$. We also let 
\begin{equation*}
\mathcal{F}(s)=\frac{1-\cos (2\pi s)}{\pi s},\qquad s>0.
\end{equation*}%
Then, we have the following:\medskip

\noindent \textbf{Lemma 4.1}. \textit{Let }$A_{\nu }$\textit{\ be given by} (%
\ref{arc-Anu}). \textit{Suppose that }$a_{\nu }$\textit{\ and }$C_{\nu }$%
\textit{\ are given by (\ref{eq:4.1}) and (\ref{Cnu}) respectively. Then} 
\begin{equation*}
\int_{\mathbb{S}^{1}}a_{\nu }(\theta )\,d\sigma (\theta )=0,\qquad \Vert
a_{\nu }\Vert _{H^{1}(\mathbb{S}^{1})}\leq 2\pi .
\end{equation*}%
\textit{Moreover, }$C_{\nu }\subset A_{\nu },$\textit{\ and consequently} 
\begin{equation}
|\theta \cdot v_{\nu }|\geq 2^{-\nu -3}\qquad \left( \theta \in \operatorname{supp}%
a_{\mu },\ \mu \neq \nu \right) .  \label{eq:4.2}
\end{equation}%
\textit{Furthermore, the real-valued function }$\Omega $\textit{\ defined
by }%
\begin{equation}
\Omega (\theta )=\sum_{\nu =1}^{\infty }c_{\nu }a_{\nu }(\theta )
\label{eq:4.3}
\end{equation}%
\textit{satisfies the cancellation condition (\ref{cancellation}), }%
\begin{equation*}
\Omega \in H^{1}(\mathbb{S}^{1}), \,\, \Vert \Omega \Vert _{H^{1}(\mathbb{S}%
^{1})}\leq 1,
\end{equation*}%
\begin{equation}
D:=\Vert \Omega \Vert _{L^{1}(\mathbb{S}^{1})}=\frac{1}{2}\sum_{\nu
=1}^{\infty }c_{\nu }=\frac{1}{4\pi },  \label{eq:4.4}
\end{equation}%
\begin{equation}
\int_{\mathbb{S}^{1}}a_{\nu }(\theta )e^{-2\pi it(\theta \cdot v_{\nu
})}d\sigma (\theta )=-\frac{i}{4}\mathcal{F}(t\varepsilon _{\nu }),t>0,
\label{eq:4.5}
\end{equation}%
\begin{equation}
\mathcal{F}\left( n_{\nu ,j}r\varepsilon _{\nu }\right) \geq c_{0}\qquad
\text{whenever } R_{\nu ,j}\leq r\leq \tfrac{65}{64}R_{\nu ,j},
\label{eq:4.6}
\end{equation}%
\textit{for every }$\nu \geq 1$\textit{\ and }$1\leq j\leq m_{\nu }$\textit{,
where $c_{0}>0$ is an absolute constant.}\textit{\ \medskip }

\begin{proof} Fix $\nu \geq 1$. For $|u|<1$, set 
\begin{equation*}
\theta _{\nu }(u)=u\,v_{\nu }+\sqrt{1-u^{2}}\,e_{\nu }.
\end{equation*}%
Then 
\begin{equation*}
\theta _{\nu }(u)\cdot v_{\nu }=u,\,\theta _{\nu }(u)\cdot e_{\nu }=\sqrt{%
1-u^{2}}
\end{equation*}%
and that 
\begin{equation*}
C_{\nu }=\{\theta _{\nu }(u):\,|u|<\varepsilon _{\nu }\}.
\end{equation*}
Therefore, 
\begin{align*}
\int\limits_{\mathbb{S}^{1}}a_{\nu }\,d\sigma & =\int_{-\varepsilon _{\nu
}}^{\varepsilon _{\nu }}a_{\nu }(\theta _{\nu }(u))d\sigma (\theta _{\nu
}(u)) \\
& =\int_{-\varepsilon _{\nu }}^{\varepsilon _{\nu }}\frac{1}{4\varepsilon
_{\nu }}\operatorname{sgn}(u)\,du=0.
\end{align*}%
Similarly 
\begin{equation*}
\Vert a_{\nu }\Vert _{L^{1}(\mathbb{S}^{1})}=\frac{1}{2}.
\end{equation*}%
Next, we verify the regular-atom conditions. If $\theta =\theta _{\nu
}(u)\in C_{\nu }$, then 
\begin{equation*}
|\theta -e_{\nu }|^{2}=2\left( 1-\sqrt{1-u^{2}}\right) =\frac{2u^{2}}{1+%
\sqrt{1-u^{2}}}\leq 2u^{2}.
\end{equation*}%
Hence 
\begin{equation*}
\operatorname{supp}a_{\nu }\subset \mathbb{S}^{1}\cap B(e_{\nu },2\varepsilon _{\nu
}).
\end{equation*}%
Also, 
\begin{equation*}
\Vert a_{\nu }\Vert _{\infty }\leq \frac{1}{4\varepsilon _{\nu }}\leq
(2\varepsilon _{\nu })^{-1}.
\end{equation*}%
Therefore $a_{\nu }$ is a regular atom and by the spherical atomic
characterization of $H^{1}(\mathbb{S}^{1})$, we have 
\begin{equation*}
\Vert a_{\nu }\Vert _{H^{1}(\mathbb{S}^{1})}\leq 2\pi .
\end{equation*}%
We now prove that $C_{\nu }\subset A_{\nu }$. If $\theta \in
C_{\nu }$, then there is a unique $t\in (-\pi /2,\pi /2)$ such that 
\begin{equation*}
\theta =(\sin (\beta _{\nu }+t),\cos (\beta _{\nu }+t)),\qquad \sin t=\theta
\cdot v_{\nu }.
\end{equation*}%
Since $|\sin t|<\varepsilon _{\nu }<1/2$, we have%
\begin{equation*}
|t|<2\varepsilon _{\nu }\leq 2^{-\nu -9}<2^{-\nu -6}.
\end{equation*}%
Thus $\theta \in A_{\nu }$. Equation \eqref{eq:4.2} now follows
directly from Lemma 3.2.

Notice that the supports of the functions $a_{\nu }$ are pairwise disjoint
since the sets $A_{\nu }$ are pairwise disjoint. Moreover, 
\begin{equation*}
\sum_{\nu =1}^{\infty }c_{\nu }\Vert a_{\nu }\Vert _{H^{1}}\leq 2\pi
\sum_{\nu =1}^{\infty }c_{\nu }=1
\end{equation*}%
by \eqref{eq:2.3}. Hence, by \cite[Theorem~2.10, p.~876]%
{ColzaniTaiblesonWeiss1984}, the series in \eqref{eq:4.3} converges in $%
H^{1}(\mathbb{S}^{1})$ and 
\begin{equation*}
\Vert \Omega \Vert _{H^{1}(\mathbb{S}^{1})}\leq 1.
\end{equation*}%
Since every $a_{\nu }$ has integral zero, it follows that $\Omega $
satisfies the cancellation condition (\ref{cancellation}). Since the
supports are pairwise disjoint, we obtain 
\begin{equation*}
\Vert \Omega \Vert _{L^{1}(\mathbb{S}^{1})}=\sum_{\nu =1}^{\infty }c_{\nu
}\Vert a_{\nu }\Vert _{L^{1}(\mathbb{S}^{1})}=\frac{1}{2}\sum_{\nu
=1}^{\infty }c_{\nu }.
\end{equation*}%
Equation \eqref{eq:4.4} follows from \eqref{eq:2.3}.

Now, to prove \eqref{eq:4.5}, notice that 
\begin{align*}
\int_{\mathbb{S}^{1}}a_{\nu }(\theta )e^{-2\pi it(\theta \cdot v_{\nu
})}\,d\sigma (\theta )& =\frac{1}{4\varepsilon _{\nu }}\int_{-\varepsilon
_{\nu }}^{\varepsilon _{\nu }}\operatorname{sgn}(u)e^{-2\pi itu}\,du \\
& =-\frac{i}{4}\frac{1-\cos (2\pi t\varepsilon _{\nu })}{\pi t\varepsilon
_{\nu }}.
\end{align*}

Finally, by \eqref{eq:3.5}, if 
\begin{equation*}
R_{\nu ,j}\leq r\leq \frac{65}{64}R_{\nu ,j},
\end{equation*}%
then 
\begin{equation*}
\frac{1}{16}\leq n_{\nu ,j}r\varepsilon _{\nu }\leq \frac{65}{1024}<\frac{1}{%
15}.
\end{equation*}%
Now, since the function $\mathcal{F}$ is continuous and strictly positive on 
$[1/16,1/15]$, we get 
\begin{equation*}
c_{0}:=\min_{1/16\leq s\leq 1/15}\mathcal{F}(s)>0.
\end{equation*}%
Thus, \eqref{eq:4.6}  follows.
\end{proof}

\section{Radial blocks at different levels}

Fix $\nu \geq 1$. For $1\leq j\leq m_{\nu }$, put 
\begin{equation*}
\tau _{\nu ,j}=10jw_{\nu },\qquad N_{\nu ,j}=\frac{R_{\nu ,j}}{128}.
\end{equation*}%
Since $L_{\nu }\geq m_{\nu }+30$, one has 
\begin{equation*}
R_{\nu ,j}=2^{L_{\nu }-j}\geq 2^{30},
\end{equation*}%
and hence $N_{\nu ,j}$ is a positive integer. Define 
\begin{equation}
B_{\nu ,j}=\bigcup_{k=0}^{N_{\nu ,j}-1}\left[ R_{\nu ,j}+k+\tau _{\nu
,j},\,R_{\nu ,j}+k+\tau _{\nu ,j}+w_{\nu }\right] ,\qquad b_{\nu ,j}=\left( 
\frac{64}{w_{\nu }}\right) ^{1/\gamma }\mathbf{1}_{B_{\nu ,j}}.
\label{eq:5.1}
\end{equation}%
For every $\eta =(\eta _{1},\ldots ,\eta _{m_{\nu }})\in \{-1,1\}^{m_{\nu }}$%
, define 
\begin{equation}
g_{\nu }^{\eta }=\sum_{j=1}^{m_{\nu }}\eta _{j}b_{\nu ,j}.  \label{eq:5.4}
\end{equation}

\noindent \textbf{Lemma 5.1}. \textit{For every }$\nu \geq 1$\textit{\ and }$%
1\leq j\leq m_{\nu }$\textit{, we have} 
\begin{equation}
|B_{\nu ,j}|=\frac{R_{\nu ,j}w_{\nu }}{128},\qquad B_{\nu ,j}\subset \left[
R_{\nu ,j},\frac{129}{128}R_{\nu ,j}\right] ,  \label{eq:5.2}
\end{equation}%
\textit{and} 
\begin{equation}
\int\limits_{B_{\nu ,j}}b_{\nu ,j}(r)\,\frac{dr}{r}\geq \frac{64^{1/\gamma }%
}{130}w_{\nu }^{\,1-1/\gamma }.  \label{eq:5.3}
\end{equation}%
\textit{The family} $\left\{ B_{\nu ,j}:\nu \geq 1,\ 1\leq j\leq m_{\nu
}\right\} $ \textit{is pairwise disjoint and the function }$g_{\nu }^{\eta }$
\textit{satisfies} 
\begin{equation}
\Vert g_{\nu }^{\eta }\Vert _{\Delta _{\gamma }}\leq 1,\qquad
\int\limits_{0}^{\infty }|g_{\nu }^{\eta }(r)|^{\gamma }\,dr<R_{\nu },\qquad
\int\limits_{0}^{\infty }|g_{\nu }^{\eta }(r)|\,\frac{dr}{r}\leq m_{\nu
}^{1/\gamma }.  \label{eq:5.5}
\end{equation}%
\textit{Furthermore,} \textit{for} $\eta ^{(\nu )}\in \{-1,1\}^{m_{\nu }}$ $%
,\nu \geq 1$\textit{,} 
\begin{equation}
b_{\ast }(r)=\sum_{\nu =1}^{\infty }g_{\nu }^{\eta ^{(\nu )}}(r)
\label{eq:5.6}
\end{equation}%
\textit{is well defined and measurable, and} 
\begin{equation}
\Vert b_{\ast }\Vert _{\Delta _{\gamma }}\leq \left( \frac{9}{8}\right)
^{1/\gamma }.  \label{eq:5.7}
\end{equation}

\noindent \textbf{Proof.} Fix $\nu \geq 1$ and $1\leq j\leq m_{\nu }$. The
set $B_{\nu ,j}$ consists of $N_{\nu ,j}$ disjoint intervals, each of length 
$w_{\nu }$. Therefore 
\begin{equation*}
|B_{\nu ,j}|=N_{\nu ,j}w_{\nu }=\frac{R_{\nu ,j}w_{\nu }}{128}.
\end{equation*}%
Furthermore, 
\begin{equation*}
\tau _{\nu ,j}=10jw_{\nu }=\frac{j}{10m_{\nu }}\leq \frac{1}{10},\qquad
w_{\nu }\leq \frac{1}{100}.
\end{equation*}%
Hence 
\begin{equation*}
-1+\tau _{\nu ,j}+w_{\nu }<0.
\end{equation*}%
The right endpoint of the last interval in $B_{\nu ,j}$ is thus strictly
smaller than 
\begin{equation*}
R_{\nu ,j}+N_{\nu ,j}=\frac{129}{128}R_{\nu ,j}.
\end{equation*}%
This proves \eqref{eq:5.2}. Since $r\leq (129/128)R_{\nu ,j}$ on $B_{\nu ,j}$%
, we have 
\begin{equation*}
\int\limits_{B_{\nu ,j}}\frac{dr}{r}\geq \frac{|B_{\nu ,j}|}{(129/128)R_{\nu
,j}}=\frac{w_{\nu }}{129}>\frac{w_{\nu }}{130}.
\end{equation*}%
Multiplying by the constant in \eqref{eq:5.1} proves \eqref{eq:5.3}.

We next prove disjointness. Since $R_{\nu ,j+1}=\frac{1}{2}R_{\nu ,j}$, by %
\eqref{eq:5.2}, we have 
\begin{equation*}
\sup B_{\nu ,j+1}<\frac{129}{256}R_{\nu ,j}<R_{\nu ,j}\leq \inf B_{\nu ,j}.
\end{equation*}%
Thus the blocks\ of level $\nu $ are pairwise disjoint. For blocks in two
consecutive levels, \eqref{eq:3.4} gives 
\begin{equation*}
R_{\nu +1,m_{\nu +1}}>32R_{\nu }.
\end{equation*}%
Every block of level $\nu $ is contained in the interval 
\begin{equation*}
\left( 0,\frac{129}{128}R_{\nu }\right] ,
\end{equation*}%
whereas every block of level $\nu +1$ lies to the right of $R_{\nu +1,m_{\nu
+1}}$. Hence the blocks belonging to different levels are also disjoint.

Now, fix a sign vector $\eta $. By disjointness within the $\nu $-level, we
obtain 
\begin{equation*}
|g_{\nu }^{\eta }(r)|^{\gamma }=\frac{64}{w_{\nu }}\sum_{j=1}^{m_{\nu }}%
\mathbf{1}_{B_{\nu ,j}}(r).
\end{equation*}%
Let $S>0$. If $S<R_{\nu ,m_{\nu }}$, then%
\begin{equation*}
\int\limits_{0}^{S}|g_{\nu }^{\eta }(r)|^{\gamma }\,dr=0.
\end{equation*}%
Otherwise, there is a unique $j\in \{1,\ldots ,m_{\nu }\}$ such that 
\begin{equation*}
R_{\nu ,j}\leq S<R_{\nu ,j-1},
\end{equation*}%
where $R_{\nu ,0}=\infty $. Since no block $B_{\nu ,\ell }$ with $\ell <j$
can intersect $(0,S)$, we get 
\begin{equation*}
\int\limits_{0}^{S}|g_{\nu }^{\eta }(r)|^{\gamma }\,dr\leq \frac{64}{w_{\nu }%
}\sum_{\ell =j}^{m_{\nu }}|B_{\nu ,\ell }|=\frac{1}{2}\sum_{\ell =j}^{m_{\nu
}}R_{\nu ,\ell }.
\end{equation*}%
Since 
\begin{equation*}
R_{\nu ,\ell }=2^{-(\ell -j)}R_{\nu ,j},\qquad \ell \geq j,
\end{equation*}%
we have 
\begin{equation*}
\frac{1}{2}\sum_{\ell =j}^{m_{\nu }}R_{\nu ,\ell }<\frac{1}{2}%
\sum_{k=0}^{\infty }2^{-k}R_{\nu ,j}=R_{\nu ,j}\leq S.
\end{equation*}%
Thus, $\Vert g_{\nu }^{\eta }\Vert _{\Delta _{\gamma }}\leq 1$. Using all
the blocks gives 
\begin{equation*}
\int\limits_{0}^{\infty }|g_{\nu }^{\eta }(r)|^{\gamma }\,dr=\frac{1}{2}%
\sum_{j=1}^{m_{\nu }}R_{\nu ,j}<R_{\nu ,1}=R_{\nu }.
\end{equation*}%
For the last estimate in \eqref{eq:5.5}, notice that 
\begin{equation*}
\int\limits_{B_{\nu ,j}}\frac{dr}{r}\leq \frac{|B_{\nu ,j}|}{R_{\nu ,j}}=%
\frac{w_{\nu }}{128}.
\end{equation*}%
Hence 
\begin{align*}
\int\limits_{0}^{\infty }|g_{\nu }^{\eta }(r)|\,\frac{dr}{r}& \leq \left( 
\frac{64}{w_{\nu }}\right) ^{1/\gamma }m_{\nu }\frac{w_{\nu }}{128} \\
& =\frac{6400^{1/\gamma }}{12800}m_{\nu }^{1/\gamma }\leq m_{\nu }^{1/\gamma
},
\end{align*}%
where the last inequality follows from $\gamma \geq 1$. This proves %
\eqref{eq:5.5}.

We now observe that the pairwise disjointness of all the blocks implies that
the series in \eqref{eq:5.6} has at most one nonzero term at each $r>0$;
hence $b_{\ast }$ is well defined and measurable.

Fix $S>0$. If $S<R_{1,m_{1}}$, then the integral of $|b_{\ast }|^{\gamma }$
over $(0,S)$ is zero. Otherwise, let $\nu $ be the largest integer for which 
\begin{equation*}
R_{\nu ,m_{\nu }}\leq S.
\end{equation*}%
Such a largest integer exists because 
\begin{equation*}
R_{\nu +1,m_{\nu +1}}>32R_{\nu }\geq 32R_{\nu ,m_{\nu }},
\end{equation*}%
so $R_{\nu ,m_{\nu }}\rightarrow \infty $. Every level $\mu <\nu $ lies
entirely to the left of the $\nu $-level. Therefore, using \eqref{eq:5.5},
we get 
\begin{align*}
\int\limits_{0}^{S}|b_{\ast }(r)|^{\gamma }\,dr& =\sum_{\mu =1}^{\nu
-1}\int_{0}^{\infty }|g_{\mu }^{\eta ^{(\mu )}}(r)|^{\gamma
}\,dr+\int\limits_{0}^{S}|g_{\nu }^{\eta ^{(\nu )}}(r)|^{\gamma }\,dr \\
& <\sum_{\mu =1}^{\nu -1}R_{\mu }+S.
\end{align*}%
By the last condition in \eqref{eq:3.4}, we obtain 
\begin{equation*}
\sum_{\mu =1}^{\nu -1}R_{\mu }<2^{-\nu -2}R_{\nu ,m_{\nu }}\leq 2^{-\nu
-2}S\leq \frac{1}{8}S.
\end{equation*}%
Consequently,%
\begin{equation*}
\int\limits_{0}^{S}|b_{\ast }(r)|^{\gamma }\,dr<\frac{9}{8}S.
\end{equation*}%
Taking the supremum over $S>0$ proves \eqref{eq:5.7}.

\section{Test functions}

This section is devoted to the construction of the test functions needed in
the subsequent analysis. Choose functions $\rho ,\zeta ,\psi \in C^{\infty }(%
\mathbb{R})$ such that 
\begin{equation*}
0\leq \rho ,\zeta ,\psi \leq 1,
\end{equation*}%
\begin{equation*}
\rho (s)=1\quad \text{for }|s|\leq \frac{3}{4},\qquad \operatorname{supp}\rho
\subset (-1,1),
\end{equation*}%
\begin{equation*}
\zeta (s)=1\quad \text{for }|s|\leq 6,\qquad \operatorname{supp}\zeta \subset (-7,7),
\end{equation*}%
and 
\begin{equation*}
\psi (s)=1\quad \text{for }1\leq s\leq \frac{13}{4},\qquad \operatorname{supp}\psi
\subset \left( \frac{1}{2},4\right) .
\end{equation*}%
For every $\nu \geq 1$, define the $1$-periodic smooth function 
\begin{equation}
\Phi _{\nu }(t)=\sum_{k\in \mathbb{Z}}\psi \left( \frac{t-k}{w_{\nu }}%
\right) .  \label{eq:6.1}
\end{equation}%
Since $m_{\nu }\geq 4$, one has $4w_{\nu }<1$. Thus, the supports of the
summands in \eqref{eq:6.1} are pairwise disjoint. In particular, 
\begin{equation*}
\Phi _{\nu }(t)=1\quad \text{if}\quad t\in \bigcup_{k\in \mathbb{Z}}\left[
k+w_{\nu },k+\frac{13}{4}w_{\nu }\right]
\end{equation*}%
while 
\begin{equation*}
\Phi _{\nu }(t)=0\quad \text{if}\quad t\notin \bigcup_{k\in \mathbb{Z}%
}\left( k+\frac{w_{\nu }}{2},k+4w_{\nu }\right) .
\end{equation*}%
For $x\in \mathbb{R}^{2}$, we write 
\begin{equation*}
s_{\nu }(x)=x\cdot v_{\nu }\text{ and }t_{\nu }(x)=x\cdot e_{\nu }.
\end{equation*}%
For $1\leq j\leq m_{\nu }$, define 
\begin{equation}
F_{\nu ,j}(x)=e^{2\pi in_{\nu ,j}s_{\nu }(x)}\rho \bigl(s_{\nu }(x)\bigr)%
\Phi _{\nu }\bigl(t_{\nu }(x)\bigr)\zeta \left( \frac{t_{\nu }(x)}{R_{\nu }}%
\right) .  \label{eq:6.2}
\end{equation}%
Thus $F_{\nu ,j}\in C_{c}^{\infty }(\mathbb{R}^{2})$. Let 
\begin{equation*}
J_{\nu ,j}=\tau _{\nu ,j}+[2w_{\nu },3w_{\nu }].
\end{equation*}%
Since $\tau _{\nu ,m_{\nu }}=\frac{1}{10}$ and $m_{\nu }\geq 4$, every $%
J_{\nu ,j}$ is contained in $(0,1)$. Define 
\begin{equation}
G_{\nu ,j}=\bigcup_{k=-4R_{\nu }}^{4R_{\nu }-1}\left\{ x\in \mathbb{R}^{2}:%
\begin{array}{l}
|s_{\nu }(x)|\leq \dfrac{1}{2}, \\[1mm] 
t_{\nu }(x)\in k+J_{\nu ,j}%
\end{array}%
\right\}  \label{eq:6.3}
\end{equation}%
and 
\begin{equation}
G_{\nu }=\bigcup_{j=1}^{m_{\nu }}G_{\nu ,j}.  \label{6.3-b}
\end{equation}%
We observe that since consecutive ones are separated by $9w_{\nu }$, the
intervals $J_{\nu ,j}$ are pairwise disjoint. Consequently, 
\begin{equation}
|G_{\nu ,j}|=8R_{\nu }w_{\nu },\qquad |G_{\nu }|=8R_{\nu }m_{\nu }w_{\nu }.
\label{eq:6.4}
\end{equation}%
For $t\in \mathbb{R}$, we write

\begin{equation*}
t\pmod 1:=t-\lfloor t\rfloor \in \lbrack 0,1)
\end{equation*}%
for the unique representative of $t+\mathbb{Z}$ in $[0,1)$. Thus, for any
interval $J\subset (0,1)$, we have

\begin{equation*}
t\pmod 1\in J\quad \Longleftrightarrow \quad t\in \bigcup_{k\in \mathbb{Z}%
}(k+J).
\end{equation*}%
Now, we have the following key lemma:\medskip

\noindent \textbf{Lemma 6.1}. \textit{Given }$\nu \geq 1$\textit{. Let }$%
1\leq j,\ell \leq m_{\nu }$\textit{, }$x\in G_{\nu ,j}$\textit{, and }$r\in
B_{\nu ,\ell }$\textit{. Then} 
\begin{equation}
\Omega (\theta )\rho \bigl(s_{\nu }(x)-r(\theta \cdot v_{\nu })\bigr)=c_{\nu
}a_{\nu }(\theta )  \label{eq:6.5}
\end{equation}%
\textit{for almost every }$\theta \in \mathbb{S}^{1}$. \textit{%
Moreover,} 
\begin{equation}
\int\limits_{\mathbb{S}^{1}}\Omega (\theta )F_{\nu ,\ell }(x-r\theta
)\,d\sigma (\theta )=%
\begin{cases}
\displaystyle-\frac{ic_{\nu }}{4}e^{2\pi in_{\nu ,j}s_{\nu }(x)}\mathcal{F}%
\left( n_{\nu ,j}r\varepsilon _{\nu }\right) , & \ell =j, \\[4mm] 
0, & \ell \neq j.%
\end{cases}
\label{eq:6.6}
\end{equation}%
\textit{In particular, with }$\kappa _{\gamma }=\frac{c_{0}\,64^{1/\gamma }}{%
520}>0$\textit{, we have} 
\begin{equation}
\left\vert T_{\Omega, b_{\nu ,j}}F_{\nu ,j}(x)\right\vert \geq \kappa
_{\gamma }c_{\nu }w_{\nu }^{\,1-1/\gamma }\qquad (x\in G_{\nu ,j}),
\label{eq:6.7}
\end{equation}%
\textit{whereas} 
\begin{equation}
T_{\Omega, b_{\nu ,\ell }}F_{\nu ,\ell }(x)=0\qquad \left( x\in G_{\nu ,j},\
\ell \neq j\right) .  \label{eq:6.8}
\end{equation}

\begin{proof} We start with the proof of \eqref{eq:6.5}. Suppose
that $\theta \in \operatorname{supp}a_{\nu }$. Then $|\theta \cdot v_{\nu }|\leq
\varepsilon _{\nu }.$ Since $r\in B_{\nu ,\ell }$, \eqref{eq:5.2} gives 
\begin{equation*}
r\leq \frac{129}{128}R_{\nu ,\ell }\leq \frac{129}{128}R_{\nu }.
\end{equation*}%
Using $R_{\nu }\varepsilon _{\nu }=1/32$, we obtain 
\begin{equation*}
\left\vert s_{\nu }(x)-r(\theta \cdot v_{\nu })\right\vert \leq \frac{1}{2}+%
\frac{129}{4096}<\frac{3}{4}.
\end{equation*}%
Hence 
\begin{equation*}
\rho \bigl(s_{\nu }(x)-r(\theta \cdot v_{\nu })\bigr)=1.
\end{equation*}%
On the other hand, suppose that $\theta \in \operatorname{supp}a_{\mu }$ with $\mu
\neq \nu $. By \eqref{eq:4.2}, we obtain $|\theta \cdot v_{\nu }|\geq
2^{-\nu -3}$. Also, by \eqref{eq:3.4}, we have 
\begin{equation*}
r\geq R_{\nu ,\ell }\geq R_{\nu ,m_{\nu }}>2^{\nu +5}.
\end{equation*}%
Therefore, $r|\theta \cdot v_{\nu }|>4$. Hence, 
\begin{equation*}
\left\vert s_{\nu }(x)-r(\theta \cdot v_{\nu })\right\vert >4-\frac{1}{2}>1.
\end{equation*}%
Thus the factor $\rho $ vanishes on every angular atom other than $a_{\nu }$%
. Since $\Omega =\sum_{\mu \geq 1}c_{\mu }a_{\mu }$, this proves %
\eqref{eq:6.5}.

We now study the remaining cutoffs on $\operatorname{supp}a_{\nu }$. Write 
\begin{equation*}
\theta =u\,v_{\nu }+\sqrt{1-u^{2}}\,e_{\nu },\qquad |u|\leq \varepsilon
_{\nu }.
\end{equation*}%
Then 
\begin{equation*}
\left\vert t_{\nu }(x)-r(\theta \cdot e_{\nu })\right\vert \leq 4R_{\nu }+%
\frac{129}{128}R_{\nu }<6R_{\nu }.
\end{equation*}%
Consequently, 
\begin{equation*}
\zeta \left( \frac{t_{\nu }(x)-r(\theta \cdot e_{\nu })}{R_{\nu }}\right) =1.
\end{equation*}%
Let 
\begin{equation*}
\eta =r-\bigl(R_{\nu ,\ell }+k+\tau _{\nu ,\ell }\bigr)
\end{equation*}%
for the unique integer $0\leq k<N_{\nu ,\ell }$ corresponding to the
interval of $B_{\nu ,\ell }$ containing $r$. Thus, $0\leq \eta \leq w_{\nu }$
and 
\begin{equation*}
r=R_{\nu ,\ell }+k+\tau _{\nu ,\ell }+\eta .
\end{equation*}%
Set 
\begin{equation*}
d=r\left( 1-\sqrt{1-u^{2}}\right) .
\end{equation*}%
By \eqref{eq:3.6}, we have $0\leq d<\frac{w_{\nu }}{4}$. Since $R_{\nu ,\ell
}$ and $k$ are integers, we obtain 
\begin{equation*}
t_{\nu }(x)-r\sqrt{1-u^{2}}\equiv t_{\nu }(x)-\tau _{\nu ,\ell }-\eta +d%
\pmod1.
\end{equation*}%
Since $x\in G_{\nu ,j}$, there is $\xi \in \lbrack 2w_{\nu },3w_{\nu }]$
such that 
\begin{equation*}
t_{\nu }(x)\equiv \tau _{\nu ,j}+\xi \pmod1.
\end{equation*}%
Therefore 
\begin{equation*}
t_{\nu }(x)-r\sqrt{1-u^{2}}\equiv 10(j-\ell )w_{\nu }+\xi -\eta +d\pmod1.
\end{equation*}%
If $\ell =j$, then it follows that 
\begin{equation*}
w_{\nu }\leq \xi -\eta +d<\frac{13}{4}w_{\nu }.
\end{equation*}%
Hence, by the definition of $\Phi _{\nu }$, we observe that 
\begin{equation*}
\Phi _{\nu }\left( t_{\nu }(x)-r\sqrt{1-u^{2}}\right) =1.
\end{equation*}%
Now, suppose that $\ell \neq j$. If $j>\ell $, then 
\begin{equation*}
10(j-\ell )w_{\nu }+\xi -\eta +d\geq 11w_{\nu }>4w_{\nu }.
\end{equation*}%
Moreover, using the observation that $10m_{\nu }w_{\nu }=1/10$, we get 
\begin{equation*}
10(j-\ell )w_{\nu }+\xi -\eta +d<\frac{1}{10}+\frac{13}{4}w_{\nu }<1.
\end{equation*}%
If $j<\ell $, then 
\begin{equation*}
-\frac{1}{10}<10(j-\ell )w_{\nu }+\xi -\eta +d<-\frac{27}{4}w_{\nu }<0.
\end{equation*}%
In this case its representative modulo one belongs to $(9/10,1)$, and in
particular lies outside $(w_{\nu }/2,4w_{\nu })$. Thus, whenever $\ell \neq
j $, we have 
\begin{equation*}
\Phi _{\nu }\left( t_{\nu }(x)-r\sqrt{1-u^{2}}\right) =0.
\end{equation*}%
Combining these estimates with \eqref{eq:6.5} and \eqref{eq:4.5}, we obtain,
when $\ell =j$, that 
\begin{align*}
& \int_{\mathbb{S}^{1}}\Omega (\theta )F_{\nu ,j}(x-r\theta )\,d\sigma
(\theta ) \\
& =c_{\nu }e^{2\pi in_{\nu ,j}s_{\nu }(x)}\int_{\mathbb{S}^{1}}a_{\nu
}(\theta )e^{-2\pi in_{\nu ,j}r(\theta \cdot v_{\nu })}\,d\sigma (\theta ) \\
& =-\frac{ic_{\nu }}{4}e^{2\pi in_{\nu ,j}s_{\nu }(x)}\mathcal{F}\left(
n_{\nu ,j}r\varepsilon _{\nu }\right) .
\end{align*}%
This proves \eqref{eq:6.6}.

Next, for $x\in G_{\nu ,j}$, equations \eqref{eq:4.6}, \eqref{eq:5.3}, and %
\eqref{eq:6.6} imply that 
\begin{align*}
\left\vert T_{\Omega, b_{\nu ,j}}F_{\nu ,j}(x)\right\vert & =\frac{c_{\nu }}{%
4}\int_{B_{\nu ,j}}b_{\nu ,j}(r)\mathcal{F}\left( n_{\nu ,j}r\varepsilon
_{\nu }\right) \frac{dr}{r} \\
& \geq \frac{c_{\nu }c_{0}}{4}\frac{64^{1/\gamma }}{130}w_{\nu
}^{\,1-1/\gamma },
\end{align*}%
which proves \eqref{eq:6.7}. Finally, equation \eqref{eq:6.8} follows by
integrating the second case of \eqref{eq:6.6} over $B_{\nu ,\ell }$.
\end{proof}

Now, we consider the Rademacher-type sum of the functions $F_{\nu ,j},1\leq
j\leq m_{\nu }$. For $\eta =(\eta _{1},\ldots ,\eta _{m_{\nu }})\in
\{-1,1\}^{m_{\nu }},$ we set 
\begin{equation}
f_{\nu }^{\eta }=\sum_{j=1}^{m_{\nu }}\eta _{j}F_{\nu ,j}.  \label{eq:6.9}
\end{equation}%
We have the following:\medskip

\noindent \textbf{Proposition 6.2}. \textit{For }$\nu \geq 1$\textit{, }$%
\eta\in\{-1,1\}^{m_{\nu }}$\textit{, and }$1<p<2$\textit{, the function }$f_{\nu
}^{\eta }$ \textit{satisfies}%
\begin{equation}
\Vert f_{\nu }^{\eta }\Vert _{L^{p}(\mathbb{R}^{2})}\leq 98^{1/p}m_{\nu
}^{1/2}(R_{\nu }w_{\nu })^{1/p}.  \label{eq:6.10}
\end{equation}%
\noindent \textbf{Proof.} Let $T_{\nu }:\mathbb{R}^{2}\rightarrow \mathbb{R}%
^{2}$ be defined by 
\begin{equation*}
T_{\nu }(s,t)=sv_{\nu }+te_{\nu }.
\end{equation*}%
Since $\{e_{\nu },v_{\nu }\}$ forms an orthonormal basis of $\mathbb{R}^{2}$%
, the map $T_{\nu }$ is invertible and $|\det T_{\nu }|=1$. Moreover, we
have 
\begin{equation*}
s_{\nu }(T_{\nu }(s,t))=(sv_{\nu }+te_{\nu })\cdot v_{\nu }=s
\end{equation*}%
and 
\begin{equation*}
t_{\nu }(T_{\nu }(s,t))=(sv_{\nu }+te_{\nu })\cdot e_{\nu }=t.
\end{equation*}

By \cite[Theorem 2.44, p.~73]{Folland}, we have 
\begin{align*}
\|f_\nu^\eta\|_{L^p(\mathbb{R}^2)}^p &= \int_{\mathbb{R}^2}|f_\nu^\eta(x)|^p%
\,dx \\
&= \int_{\mathbb{R}^2} |f_\nu^\eta(T_\nu(s,t))|^p\,ds\,dt \\
&= \int_{\mathbb{R}}\int_{\mathbb{R}} |\rho(s)|^p |\Phi_\nu(t)|^p \left|
\zeta\left(\frac{t}{R_\nu}\right) \right|^p \left| \sum_{j=1}^{m_\nu} \eta_j
e^{2\pi i2^j s} \right|^p \,ds\,dt.
\end{align*}

Since $\operatorname{supp}\rho \subset (-1,1)$ and $\operatorname{supp}\zeta \subset (-7,7)$%
, we obtain 
\begin{equation*}
\Vert f_{\nu }^{\eta }\Vert _{L^{p}(\mathbb{R}^{2})}^{p}\leq
\int_{-1}^{1}\left\vert \sum_{j=1}^{m_{\nu }}\eta _{j}e^{2\pi
i2^{j}s}\right\vert ^{p}ds\int_{-7R_{\nu }}^{7R_{\nu }}|\Phi _{\nu
}(t)|^{p}\,dt.
\end{equation*}%
However, on every unit interval $I$, we have 
\begin{equation*}
\left\vert I\cap \operatorname{supp}\Phi _{\nu }\right\vert \leq \frac{7w_{\nu }}{2}.
\end{equation*}%
Therefore 
\begin{equation*}
\left\vert \left\{ t\in \lbrack -7R_{\nu },7R_{\nu }]:\Phi _{\nu }(t)\neq
0\right\} \right\vert \leq 14R_{\nu }\frac{7w_{\nu }}{2} \\
=49R_{\nu }w_{\nu }.
\end{equation*}%
Hence, using $0\leq \Phi _{\nu }\leq 1$, 
\begin{equation*}
\int_{-7R_{\nu }}^{7R_{\nu }}|\Phi _{\nu }(t)|^{p}\,dt\leq 49R_{\nu }w_{\nu
}.
\end{equation*}%
On the other hand, since the $2^{j},\,j=1,\dots ,m_{\nu }$, are distinct
integers, the orthogonality on $[-1,1]$ gives 
\begin{equation*}
\int_{-1}^{1}\left\vert \sum_{j=1}^{m_{\nu }}\eta _{j}e^{2\pi
i2^{j}s}\right\vert ^{2}ds=2\sum_{j=1}^{m_{\nu }}|\eta _{j}|^{2}=2m_{\nu }.
\end{equation*}%
Since $p<2$, H\"{o}lder's inequality gives 
\begin{equation*}
\left\Vert \sum_{j=1}^{m_{\nu }}\eta _{j}e^{2\pi i2^{j}s}\right\Vert
_{L^{p}([-1,1])}\leq 2^{1/p-1/2}\left\Vert \sum_{j=1}^{m_{\nu }}\eta
_{j}e^{2\pi i2^{j}s}\right\Vert _{L^{2}([-1,1])} \\
=2^{1/p}m_{\nu }^{1/2}.
\end{equation*}%
Therefore 
\begin{equation*}
\int\limits_{-1}^{1}\left\vert \sum_{j=1}^{m_{\nu }}\eta _{j}e^{2\pi
i2^{j}s}\right\vert ^{p}ds\leq 2m_{\nu }^{p/2}.
\end{equation*}%
Combining the preceding estimates, we get 
\begin{equation*}
\Vert f_{\nu }^{\eta }\Vert _{L^{p}(\mathbb{R}^{2})}^{p}\leq \left( 2m_{\nu
}^{p/2}\right) \left( 49R_{\nu }w_{\nu }\right) \\
=98\,m_{\nu }^{p/2}R_{\nu }w_{\nu }.
\end{equation*}%
Hence, (\ref{eq:6.10}) follows by taking the $p$-th root.

\section{Khintchine-type estimate}

Fix $\nu \geq 1$. For $\eta =(\eta _{1},\ldots ,\eta _{m_{\nu }})\in
\{-1,1\}^{m_{\nu }}$, let $g_{\nu }^{\eta }$ and $f_{\nu }^{\eta }$ be given
by (\ref{eq:5.4}) and (\ref{eq:6.9}), respectively. Then, we have the
following:\medskip

\noindent\textbf{Lemma 7.1}. \textit{For every }$\nu \geq 1$\textit{, there
exists a sign vector }$\eta ^{(\nu )}\in \{-1,1\}^{m_{\nu }}$ \textit{such
that the functions} 
\begin{equation}
g_{\nu }=g_{\nu }^{\eta ^{(\nu )}}\text{ and }f_{\nu }=f_{\nu }^{\eta ^{(\nu
)}},  \label{eq:7.1}
\end{equation}%
\textit{satisfy }%
\begin{equation}
\frac{\Vert T_{\Omega, g_{\nu }}f_{\nu }\Vert _{L^{p}(G_{\nu })}}{\Vert
f_{\nu }\Vert _{L^{p}(\mathbb{R}^{2})}}\geq A_{p,\gamma }\,c_{\nu }m_{\nu
}^{\delta },  \label{eq:7.2}
\end{equation}%
\textit{where} 
\begin{equation*}
A_{p,\gamma }=\kappa _{\gamma }\left( \frac{4}{49}\right)
^{1/p}100^{\,1/\gamma -1}>0.
\end{equation*}

\begin{proof} Let the average over the finite set $%
\{-1,1\}^{m_{\nu }}$ be denoted by 
\begin{equation*}
\mathbb{E}_{\eta }H(\eta )=2^{-m_{\nu }}\sum_{\eta \in \{-1,1\}^{m_{\nu
}}}H(\eta ).
\end{equation*}%
For $1\leq j,\ell \leq m_{\nu }$, we have 
\begin{equation*}
\mathbb{E}_{\eta }(\eta _{j}\eta _{\ell })=%
\begin{cases}
1, & j=\ell , \\ 
0, & j\neq \ell .%
\end{cases}%
\end{equation*}%
By the linearity of $T_{\Omega, b}f$ in both $b$ and $f$, \ we obtain%
\begin{align*}
\mathbb{E}_{\eta }\left[ T_{\Omega, g_{\nu }^{\eta }}f_{\nu }^{\eta }\right]
& =\mathbb{E}_{\eta }\left[ \sum_{j=1}^{m_{\nu }}\sum_{\ell =1}^{m_{\nu
}}\eta _{j}\eta _{\ell }T_{\Omega, b_{\nu ,j}}F_{\nu ,\ell }\right] \\
& =\sum_{j=1}^{m_{\nu }}T_{\Omega, b_{\nu ,j}}F_{\nu ,j}.
\end{align*}

By Minkowski's inequality, we obtain 
\begin{equation*}
\left\Vert \sum_{j=1}^{m_{\nu }}T_{\Omega, b_{\nu ,j}}F_{\nu ,j}\right\Vert
_{L^{p}(G_{\nu })}\leq \mathbb{E}_{\eta }\left\Vert T_{\Omega, g_{\nu }^{\eta }}f_{\nu }^{\eta }\right\Vert _{L^{p}(G_{\nu })},
\end{equation*}%
where $G_{\nu }$ is given by (\ref{6.3-b}). Consequently, there exists a
sign vector $\eta ^{(\nu )}$ for which 
\begin{equation*}
\left\Vert T_{\Omega, g_{\nu }^{\eta ^{(\nu )}}}f_{\nu }^{\eta ^{(\nu
)}}\right\Vert _{L^{p}(G_{\nu })}\geq \left\Vert \sum_{j=1}^{m_{\nu
}}T_{\Omega, b_{\nu ,j}}F_{\nu ,j}\right\Vert _{L^{p}(G_{\nu })}.
\end{equation*}%
We estimate the last norm. If $x\in G_{\nu ,j}$, then \eqref{eq:6.8} gives 
\begin{equation*}
T_{\Omega, b_{\nu ,\ell }}F_{\nu ,\ell }(x)=0\qquad (\ell \neq j),
\end{equation*}%
while \eqref{eq:6.7} gives 
\begin{equation*}
\left\vert T_{\Omega, b_{\nu ,j}}F_{\nu ,j}(x)\right\vert \geq \kappa
_{\gamma }c_{\nu }w_{\nu }^{\,1-1/\gamma }.
\end{equation*}%
Since the sets $G_{\nu ,j}$ are pairwise disjoint, by \eqref{eq:6.4}, we get 
\begin{align*}
\left\Vert \sum_{j=1}^{m_{\nu }}T_{\Omega, b_{\nu ,j}}F_{\nu ,j}\right\Vert
_{L^{p}(G_{\nu })}& \geq \kappa _{\gamma }c_{\nu }w_{\nu }^{\,1-1/\gamma
}|G_{\nu }|^{1/p} \\
& =\kappa _{\gamma }c_{\nu }w_{\nu }^{\,1-1/\gamma }(8R_{\nu }m_{\nu }w_{\nu
})^{1/p}.
\end{align*}%
On the other hand, \eqref{eq:6.10} gives 
\begin{equation*}
\Vert f_{\nu }^{\eta ^{(\nu )}}\Vert _{L^{p}(\mathbb{R}^{2})}\leq
98^{1/p}m_{\nu }^{1/2}(R_{\nu }w_{\nu })^{1/p}.
\end{equation*}%
Hence 
\begin{align*}
\frac{\Vert T_{\Omega, g_{\nu }}f_{\nu }\Vert _{L^{p}(G_{\nu })}}{\Vert
f_{\nu }\Vert _{L^{p}(\mathbb{R}^{2})}}& \geq \kappa _{\gamma }\left( \frac{8%
}{98}\right) ^{1/p}c_{\nu }m_{\nu }^{\,1/p-1/2}w_{\nu }^{\,1-1/\gamma } \\
& =\kappa _{\gamma }\left( \frac{4}{49}\right) ^{1/p}100^{\,1/\gamma
-1}c_{\nu }m_{\nu }^{\,1/p+1/\gamma -3/2}.
\end{align*}%
By \eqref{eq:1.1}, the last exponent is the parameter $\delta $ given by (%
\ref{eq:1.1}). This proves \eqref{eq:7.2}.
\end{proof}

\section{Blow-up of the $L^{p}$ norm}

In this section, we shall show that our singular integral operator is not
bounded on $L^{p}$ \ for a certain radial function and the kernel $\Omega $
given by (\ref{eq:4.3}). In order to do so, we shall use Lemma 5.1. For every 
$\nu \geq 1$, let $g_{\nu }$ and $f_{\nu }$ be the functions selected in
Lemma 7.1. We now fix 
\begin{equation*}
b_{\ast }=\sum_{\nu =1}^{\infty }g_{\nu }.
\end{equation*}%
By Lemma 5.1, $b_{\ast }$ is a real-valued measurable function satisfying 
\begin{equation*}
\Vert b_{\ast }\Vert _{\Delta _{\gamma }}\leq \left( \frac{9}{8}\right)
^{1/\gamma }.
\end{equation*}

For a fixed $\nu $, we write 
\begin{equation*}
b_{<\nu }=\sum_{\mu =1}^{\nu -1}g_{\mu }
\end{equation*}%
and 
\begin{equation*}
b_{>\nu }=\sum_{\mu =\nu +1}^{\infty }g_{\mu }.
\end{equation*}%
Thus 
\begin{equation*}
b_{\ast }=b_{<\nu }+g_{\nu }+b_{>\nu }.
\end{equation*}

\noindent \textbf{Lemma 8.1}. \textit{For every }$\nu \geq 1$\textit{, the
following inequality holds} 
\begin{equation}
\Vert T_{\Omega, b_{<\nu }}f_{\nu }\Vert _{L^{p}(\mathbb{R}^{2})}\leq
D\left( \sum_{\mu =1}^{\nu -1}m_{\mu }^{1/\gamma }\right) \Vert f_{\nu
}\Vert _{L^{p}(\mathbb{R}^{2})},  \label{eq:8.1}
\end{equation}%
\textit{where }$D=\Vert \Omega \Vert _{L^{1}(\mathbb{S}^{1})}$\textit{\ is
defined in \eqref{eq:4.4}. Moreover, }%
\begin{equation}
T_{\Omega, b_{>\nu }}f_{\nu }(x)=0  \label{eq:8.2}
\end{equation}%
\textit{for every }$x\in G_{\nu }$\textit{. Consequently, }%
\begin{equation}
\frac{\Vert T_{\Omega, b_{\ast }}f_{\nu }\Vert _{L^{p}(G_{\nu })}}{\Vert
f_{\nu }\Vert _{L^{p}(\mathbb{R}^{2})}}\geq A_{p,\gamma }c_{\nu }m_{\nu
}^{\delta }-D\sum_{\mu =1}^{\nu -1}m_{\mu }^{1/\gamma },  \label{eq:8.3}
\end{equation}%
\textit{and} 
\begin{equation}
\lim_{\nu \rightarrow \infty }\frac{\Vert T_{\Omega, b_{\ast }}f_{\nu }\Vert
_{L^{p}(\mathbb{R}^{2})}}{\Vert f_{\nu }\Vert _{L^{p}(\mathbb{R}^{2})}}%
=\infty .  \label{eq:8.4}
\end{equation}

\begin{proof} Since $b_{<\nu }$ is a finite sum of compactly
supported radial functions whose supports are bounded away from the origin,
the corresponding kernel 
\begin{equation*}
K_{<\nu }(y)=\frac{b_{<\nu }(|y|)\Omega (y^{\prime })}{|y|^{2}},\qquad y\neq
0,
\end{equation*}%
belongs to $L^{1}(\mathbb{R}^{2})$. By polar coordinates, we have 
\begin{equation*}
\Vert K_{<\nu }\Vert _{L^{1}(\mathbb{R}^{2})}=\Vert \Omega \Vert _{L^{1}(%
\mathbb{S}^{1})}\int\limits_{0}^{\infty }|b_{<\nu }(r)|\,\frac{dr}{r}.
\end{equation*}%
By the disjointness of the radial supports and \eqref{eq:5.5}, we have 
\begin{equation*}
\int\limits_{0}^{\infty }|b_{<\nu }(r)|\,\frac{dr}{r}=\sum_{\mu =1}^{\nu
-1}\int\limits_{0}^{\infty }|g_{\mu }(r)|\,\frac{dr}{r}\leq \sum_{\mu
=1}^{\nu -1}m_{\mu }^{1/\gamma }.
\end{equation*}%
Therefore 
\begin{equation*}
\Vert K_{<\nu }\Vert _{L^{1}(\mathbb{R}^{2})}\leq D\sum_{\mu =1}^{\nu
-1}m_{\mu }^{1/\gamma }.
\end{equation*}%
Since $T_{\Omega, b_{<\nu }}f_{\nu }=K_{<\nu }\ast f_{\nu }$, the inequality %
\eqref{eq:8.1} follows by an application of Young's inequality.

Now, we turn to the verification of \eqref{eq:8.2}. By the definition of
the functions $F_{\nu ,j}$ in \eqref{eq:6.2}, we obtain 
\begin{equation*}
\operatorname{supp}f_{\nu }\subset \left\{ y\in \mathbb{R}^{2}:|s_{\nu }(y)|<1,\
|t_{\nu }(y)|<7R_{\nu }\right\} .
\end{equation*}%
Hence, if $f_{\nu }(y)\neq 0$, then 
\begin{equation*}
|y|<\sqrt{1+49R_{\nu }^{2}}<8R_{\nu }.
\end{equation*}%
On the other hand, if $x\in G_{\nu }$, then 
\begin{equation*}
|x|\leq \sqrt{\frac{1}{4}+16R_{\nu }^{2}}<5R_{\nu }.
\end{equation*}%
Consequently, if \ $f_{\nu }(x-r\theta )\neq 0$ for some $x\in G_{\nu }$, $%
r>0$, and $\theta \in \mathbb{S}^{1}$, then 
\begin{equation*}
r=|x-(x-r\theta )|\leq |x|+|x-r\theta |<13R_{\nu }.
\end{equation*}%
By \eqref{eq:3.4}, we have $R_{\nu +1,m_{\nu +1}}>32R_{\nu }. \, $Thus, $b_{>\nu
}(r)=0$ whenever $0<r<32R_{\nu }$. It follows from the preceding bound $%
r<13R_{\nu }$ that 
\begin{equation*}
b_{>\nu }(r)f_{\nu }(x-r\theta )=0
\end{equation*}%
for every $x\in G_{\nu }$ and every $\theta \in \mathbb{S}^{1}$. This proves %
\eqref{eq:8.2}.

On $G_{\nu }$, we therefore have 
\begin{equation*}
T_{\Omega, b_{\ast }}f_{\nu }=T_{\Omega, b_{<\nu }}f_{\nu }+T_{\Omega, g_{\nu }}f_{\nu }.
\end{equation*}%
The reverse triangle inequality, together with \eqref{eq:7.2} and %
\eqref{eq:8.1}, gives 
\begin{equation*}
\frac{\Vert T_{\Omega, b_{\ast }}f_{\nu }\Vert _{L^{p}(G_{\nu })}}{\Vert
f_{\nu }\Vert _{L^{p}(\mathbb{R}^{2})}}\geq A_{p,\gamma }c_{\nu }m_{\nu
}^{\delta }-D\sum_{\mu =1}^{\nu -1}m_{\mu }^{1/\gamma },
\end{equation*}%
which proves \eqref{eq:8.3}. Finally, by Lemma 3.1, we get $c_{\nu }m_{\nu
}^{\delta }\longrightarrow \infty $ and 
\begin{equation*}
\lim_{\nu \rightarrow \infty }\frac{\sum_{\mu =1}^{\nu -1}m_{\mu }^{1/\gamma
}}{c_{\nu }m_{\nu }^{\delta }}\longrightarrow 0.
\end{equation*}%
Hence the right-hand side of \eqref{eq:8.3} tends to $+\infty $. Since 
\begin{equation*}
\Vert T_{\Omega, b_{\ast }}f_{\nu }\Vert _{L^{p}(\mathbb{R}^{2})}\geq \Vert
T_{\Omega, b_{\ast }}f_{\nu }\Vert _{L^{p}(G_{\nu })},
\end{equation*}%
equation \eqref{eq:8.4} follows.
\end{proof}

\section{Concluding the proof of the main result}

We now complete the proof of  the Main Theorem. Recall that the function $%
\Omega $ was fixed in \eqref{eq:4.3} and satisfies the cancellation
condition (\ref{cancellation}), $\Omega \in H^{1}(\mathbb{S}^{1})$, and $%
\Vert \Omega \Vert _{H^{1}(\mathbb{S}^{1})}\leq 1$. Let $b_{\ast }$ be defined as in
Lemma 5.1. By \eqref{eq:5.7}, we have 
\begin{equation*}
\Vert b_{\ast }\Vert _{\Delta _{\gamma }}\leq \left( \frac{9}{8}\right)
^{1/\gamma }.
\end{equation*}

We set 
\begin{equation}
b=\left( \frac{8}{9}\right) ^{1/\gamma }b_{\ast }.  \label{eq:9.1}
\end{equation}%
Then $b$ is real-valued and measurable, and  
\begin{equation*}
\Vert b\Vert _{\Delta _{\gamma }}=\left( \frac{8}{9}\right) ^{1/\gamma
}\Vert b_{\ast }\Vert _{\Delta _{\gamma }}\leq 1.
\end{equation*}%
Thus the pair $(b,\Omega )$ satisfies all the normalization requirements in
\ the statement of the Main Theorem. For every $\nu \geq 1$, the function $%
f_{\nu }$ selected in \eqref{eq:7.1} belongs to $C_{c}^{\infty }(\mathbb{R}%
^{2})$. By linearity of the operator in the radial function, we have 
\begin{equation*}
T_{\Omega, b}f_{\nu }=\left( \frac{8}{9}\right) ^{1/\gamma }T_{\Omega, b_{\ast
}}f_{\nu }.
\end{equation*}%
Consequently, \eqref{eq:8.4} gives 
\begin{equation}
\lim_{\nu \rightarrow \infty }\frac{\Vert T_{\Omega, b}f_{\nu }\Vert _{L^{p}(%
\mathbb{R}^{2})}}{\Vert f_{\nu }\Vert _{L^{p}(\mathbb{R}^{2})}}=\infty .
\label{eq:9.2}
\end{equation}

\section{Singular integrals along homogeneous mappings}\label{sec:hom}

\subsection{Setting and main result}\label{sec:setting}

In this section, we let $n\ge2$, $m\ge1$, and $d=(d_1,\dots,d_m)\in(\R\setminus\{0\})^m$. Let
$\delta_t(x)=(t^{d_1}x_1,\dots,t^{d_m}x_m)$ for $t>0$. A map
$\Phi:\R^n\setminus\{0\}\to\R^m$ is \emph{homogeneous of degree $d$} if
$\Phi(ty)=\delta_t\Phi(y)$ for all $t>0$, $y\ne0$. We always assume that
$\Phi|_{\Sph}$ is real-analytic. 

Let $e_1,\dots,e_\lambda$ be the \emph{distinct} values among $d_1,\dots,d_m$. For
$1\le u\le\lambda$ put $o_u=\#\{j:d_j=e_u\}$, and for $\xi\in\R^m$ let
$\xi^u=(\xi_j)_{d_j=e_u}\in\R^{o_u}$ and $\Phi^u=(\Phi_j)_{d_j=e_u}$ (the $u$-th
\emph{group}). Thus $\xi\cdot\delta_t\Phi(y')=\sum_{u}t^{e_u}\,\xi^u\cdot\Phi^u(y')$.

For $\Omega\in L^1(\Sph)$ with $\int_{\Sph}\Omega\,d\sigma=0$, $h\in\Delta_\gamma(\R_+)$ and
$k\in\Z$ define the measure $\sigma_k=\sigma_{k}^{\Omega,h,\Phi}$ on $\R^m$ by
\[
 \int f\,d\sigma_k=\int_{2^k\le\abs y<2^{k+1}}f(\Phi(y))\,\Omega(y')\,h(\abs y)\,\abs y^{-n}\,dy
 \]
 \[
 =c_n\int_{2^k}^{2^{k+1}}\!\!\int_{\Sph}f(\delta_t\Phi(y'))\,\Omega(y')\,d\sigma(y')\,h(t)\frac{dt}{t},
\]
and
\[
 Tf=T_{\Omega,h,\Phi}f=\sum_{k\in\Z}\sigma_k*f.
\]
(Convergence is   in the sense of distributions. It also holds a.e. 
for $f \in L^p$ under suitable conditions. See Remark~\ref{rem:pointwise}.)

\begin{thm}\label{thm:main}
Let $\Phi$ be as above, $\Omega\in H^1(\Sph)$ with $\int\Omega\,d\sigma=0$, and
$h\in\Delta_\gamma(\R_+)$ for some $\gamma>1$. Then for every $p$ with
\[
 \Big|\frac1p-\frac12\Big|<\min\Big\{\frac12,\frac1{\gamma'}\Big\}
\]
there is $C_p >0$, depending only on $p,n,m,d,\gamma$ and $\Phi$, such that
\[
 \norm{Tf}_{L^p(\R^m)}\le C_p\,\norm h_{\Delta_\gamma}\norm\Omega_{H^1(\Sph)}\norm f_{L^p(\R^m)},\qquad f\in\mathcal S(\R^m).
\]
Moreover the same bound holds for $\sum_{k\in F}\sigma_k*f$, uniformly over all finite sets $F\subset\Z$.
\end{thm}

\begin{rem}\label{rem:reduction}
Since $\Delta_\gamma\subset\Delta_2$ for $\gamma\ge2$, and $\min\{1/2,1/\gamma'\}=1/2$ for
$\gamma\ge2$, it suffices to treat $1<\gamma\le2$. By linearity in $h$ we may assume
$\norm h_{\Delta_\gamma}=1$. Put
\begin{equation}\label{eq:p0}
 p_0=\frac{2\gamma}{2-\gamma}\quad(1<\gamma<2),\qquad p_0=\infty\quad(\gamma=2).
\end{equation}
Then $\frac12-\frac1{p_0}=\frac1{\gamma'}$, so the set of $p$ in the theorem is $(p_0',p_0)$.
\end{rem}

For $0<\varepsilon<N<\infty$ and $f\in\mathcal S(\R^m)$ let
\[
 T_{\varepsilon,N}f(x)=\int_{\varepsilon<\abs y<N}f(x-\Phi(y))\,\Omega(y')\,h(\abs y)\,\abs y^{-n}\,dy,
 \]
 \[ T^*f(x)=\sup_{0<\varepsilon<N<\infty}\abs{T_{\varepsilon,N}f(x)} .
\]

\begin{thm}\label{thm:max}
Let $\Phi$ and $\Omega$ be as in Theorem~\ref{thm:main}, and let $h\in\Delta_\gamma(\R_+)$ for every $\gamma\in(1,\infty)$. Then for every $p\in(1,\infty)$
\[
 \norm{T^*f}_{L^p(\R^m)}\le C_p\,\norm h_{\Delta_{p'+1}}\norm\Omega_{H^1(\Sph)}\norm f_{L^p(\R^m)},\qquad f\in\mathcal S(\R^m),
\]
with $C_p$ depending only on $p,n,m,d$ and $\Phi$.
\end{thm}

\begin{rem}
Every $h\in L^\infty(\R_+)$ satisfies the hypothesis on $h$ in Theorem~\ref{thm:max}; this is the hypothesis under which Fan--Pan treat the maximal truncated operator for polynomial mappings \cite[Theorem~7.7]{FP SUB}.
\end{rem}

The proofs of Theorems~\ref{thm:main} and \ref{thm:max} are given in \S\ref{sec:proof} and \S\ref{sec:maxtrunc}, respectively. 

\subsection{Preliminary lemmas}\label{sec:prelim}

\subsubsection{Analytic functions on the sphere}

\begin{lem}\label{lem:sublevel}
Let $V$ be a finite-dimensional space of real-analytic functions on $\Sph$, let
$V_0=\operatorname{span}(V\cup\{1_{\Sph}\})$ (where $1_{\Sph}$ is the constant function $1$; $V_0=V$ if $1\in V$), and fix a norm $\norm\cdot$ on $V_0$. There are $\delta=\delta(V)>0$
and $C=C(V) >0$ such that for all $g\in V$
\[
 \sup_{z\in\R}\int_{\Sph}\abs{g(y)-z}^{-\delta}\,d\sigma(y)\le C\Big\|g-\int_{\Sph}g\,d\sigma\Big\|^{-\delta}.
\]
The same holds with $\delta$ replaced by any $\kappa\in(0,\delta]$ (with $C$ replaced by $C^{\kappa/\delta}$).
\end{lem}

\begin{proof}
Both sides are unchanged under $g\mapsto g+c$, and scale like $t^{-\delta}$
under $g\mapsto tg$. So it suffices to bound the left side uniformly over
$\mathcal K=\{g\in V_0:\norm g=1,\int_{\Sph} g\,d\sigma=0\}$, a compact set of nonconstant functions, and
over $z\in\R$. Since $\norm\cdot_\infty$ is a norm on $V_0$, equivalent to $\norm\cdot$, there are $0<c_1\le c_2$ with
$c_1\le\norm g_\infty\le c_2$ on $\mathcal K$. If $\abs z>2c_2$ then $\abs{g-z}\ge\abs z/2>c_2$, so the integrand is bounded by $c_2^{-\delta}$. Fix a basis
$g_1,\dots,g_N$ of $V_0$. The set $U_2=\{(a,z)\in\R^N\times\R:\sum a_jg_j\text{ is not constant}\}$ (no condition on $z$) is open:
if $\sum a_jg_j(y_1)\ne\sum a_jg_j(y_2)$ for some $y_1,y_2\in\Sph$, the same holds for all $a'$ near $a$, since
$a\mapsto\sum a_j(g_j(y_1)-g_j(y_2))$ is continuous. It
contains the (compact) parameter set coming from $\mathcal K\times[-2c_2,2c_2]$ (elements of $\mathcal K$ have mean $0$ and norm $1$, hence are nonconstant), and for
$(a,z)\in U_2$ the function $\sum a_jg_j-z$ is not identically zero on the connected analytic manifold
$\Sph$ ($n\ge2$), hence on any open subset. Cover $\Sph$ by finitely many analytic charts and apply
Lemma~2.6 of Cheng \cite{Cheng} in each chart. The last statement follows from H\"older's inequality.
\end{proof}

\subsubsection{Oscillatory integrals}

\begin{lem}[{\cite{Cheng}}{\cite{RS}}]\label{lem:RS}
Let $e_1,\dots,e_\lambda$ be distinct nonzero real numbers. There is $C$ such that for all
$\mu\in\R^\lambda$ and $\psi\in C^1([\tfrac12,1])$,
\[
 \Big|\int_{1/2}^1 e^{i(\mu_1t^{e_1}+\dots+\mu_\lambda t^{e_\lambda})}\psi(t)\,dt\Big|
 \le C\abs{\mu_1}^{-1/\lambda}\big(\norm\psi_\infty+\norm{\psi'}_1\big).
\]
Since the order of the exponents is arbitrary, the same holds with $\mu_j$ in place of $\mu_1$ for each $j$.
Consequently, for every $k\in\Z$ and $j$,
\[
 \Big|\int_{2^k}^{2^{k+1}}e^{i\sum_l\mu_lt^{e_l}}\frac{dt}t\Big|\le C\min\{1,(2^{ke_j}\abs{\mu_j})^{-1/\lambda}\}.
\]
\end{lem}

\begin{lem}\label{lem:poly}
Let $q\ge1$ and $0<\kappa<1/q$. There is $C=C(q,\kappa)$ such that for every real polynomial
$p(\cdot)$ of degree $q$ with leading coefficient $\alpha$, every $c\in\R$ and $r>0$,
\[
 \int_{-r}^{r}\abs{p(x)-c}^{-\kappa}dx\le C\,r\,(r^q\abs\alpha)^{-\kappa}.
\]
Moreover, if $H$ is a homogeneous polynomial of degree $q$ on $\R^{n-1}$ with coefficient vector of norm
$\norm H$, there is a unit vector $\eta$ with $\abs{(\eta\cdot\nabla)^qH}\ge c_{n,q}\norm H$ (cf.\ \cite[(5.10)--(5.11)]{FP SUB}).
Equivalently, after a rotation taking $\eta$ to $e_1$, the coefficient of $x_1^q$ in $H$ has modulus $\ge c_{n,q}\norm H/q!$.
\end{lem}

\begin{proof}
\emph{First part.} Substituting $x=ry$, the integral equals $r\int_{-1}^1\abs{P(y)}^{-\kappa}dy$ with $P(y)=p(ry)-c$, a polynomial of degree $q$ whose $y^q$-coefficient is $\alpha r^q$ (the constant $-c$ only changes the constant term). Let $N$ be the sum of the absolute values of the coefficients of $P$; then $N\ge\abs\alpha r^q$. By the inequality of Ricci--Stein \cite[p.~182, (2.1)]{RS}, $\int_{-1}^1\abs{Q(y)}^{-\kappa}dy\le A_{\kappa,q}$ for every polynomial $Q$ of degree $\le q$ with coefficients of absolute sum $1$ and $\kappa<1/q$. Applying it to $Q=P/N$,
\[
 \int_{-r}^r\abs{p(x)-c}^{-\kappa}dx=r\,N^{-\kappa}\int_{-1}^1\abs{Q}^{-\kappa}dy\le A_{\kappa,q}\,r\,N^{-\kappa}\le A_{\kappa,q}\,r\,(r^q\abs\alpha)^{-\kappa}.
\]

\emph{Second part.} For a homogeneous polynomial $H$ of degree $q$, the coefficient of $t^q$ in $H(x+t\eta)$ is $H(\eta)$, and it also equals
$\frac1{q!}(\eta\cdot\nabla)^qH(x)$; thus $(\eta\cdot\nabla)^qH\equiv q!\,H(\eta)$ is a constant. On the finite-dimensional space of homogeneous polynomials of
degree $q$ on $\R^{n-1}$, $H\mapsto\max_{\abs\eta=1}\abs{H(\eta)}$ is a norm (if $H$ vanishes on the unit sphere it vanishes everywhere, by homogeneity).
All norms on this space are equivalent, so $\max_{\abs\eta=1}\abs{H(\eta)}\ge c\norm H$, and a maximizing $\eta$ works. After a rotation $R$ with $R e_1=\eta$, the
coefficient of $x_1^q$ in $H\circ R$ is $H(\eta)$.
\end{proof}

\subsubsection{Lacunary families and maximal functions}

For a sequence of measures $\{\tau_k\}_{k\in\Z}$ put $\tau^*f=\sup_k\big||\tau_k|*f\big|$.

\begin{lem}[{\cite{Pan}}]\label{lem:DRdF}
Let $a\in(0,\infty)\setminus\{1\}$, $\theta>0$, $A>0$, $p_1\in(2,\infty)$, and let $L:\R^m\to\R^{\tilde{m}}$ be a
nonzero linear map. Suppose $\{\tau_k\}$ satisfies
\begin{enumerate}
\item[(i)] $\norm{\tau_k}\le A$;
\item[(ii)] $\abs{\ft{\tau_k}(\xi)}\le A\min\{a^k\abs{L\xi},(a^k\abs{L\xi})^{-\theta}\}$;
\item[(iii)] $\big\|(\sum_k\abs{\tau_k*g_k}^2)^{1/2}\big\|_{p_1}\le A\big\|(\sum_k\abs{g_k}^2)^{1/2}\big\|_{p_1}$ for all $\{g_k\}$.
\end{enumerate}
Then for $p_1'<p<p_1$ there is $C=C(p,p_1,m,{\tilde{m}},a,\theta,A)$, independent of $L$, such that
\[
 \Big\|\Big(\sum_k\abs{\tau_k*f}^2\Big)^{1/2}\Big\|_p+\Big\|\sum_k\tau_k*f\Big\|_p\le C\norm f_p .
\]
The same holds for $\sum_{k\in F}\tau_k*f$, uniformly in $F\subset\Z$.
\end{lem}
\noindent(The cited lemma is stated for $a>1$; the case $a<1$ is reduced to it by $k\mapsto-k$. The
uniformity in $F$ follows because replacing $\tau_k$ by $1_F(k)\tau_k$ preserves (i)--(iii).)
\subsection{Maximal and square-function bounds along homogeneous curves}\label{sec:maximal}

For $c\in\R^m$ write $\delta_tc=\sum_{l}t^{e_l}c^{(l)}$, where $c^{(l)}\in\R^m$ keeps the coordinates $c_j$ with
$d_j=e_l$ and has $0$ elsewhere.

\begin{lem}\label{lem:monomial}
For $1<q\le\infty$ there is $C=C(q,m,d)$ such that for all $c\in\R^m$ and $f\in L^q(\R^m)$,
\[
 \Big\|\sup_{k\in\Z}\int_{2^k}^{2^{k+1}}\abs{f(x-\delta_tc)}\frac{dt}t\Big\|_{L^q_x}\le C\norm f_q .
\]
\end{lem}

\begin{proof}
If $c=0$ the left side is $\log2\,\norm f_q$. Otherwise this is the case $k=1$ of Ricci--Stein \cite[Lemma~7.2]{RS2}. Indeed,
let $\mu^c$ be the measure $\int g\,d\mu^c=\int_1^2g(\delta_tc)\,\frac{dt}t$, supported on the orbit of $c$ under $\{\delta_t\}$, and
$\mu^c_s$ its dilate by $\delta_s$. Then
$\int_{2^k}^{2^{k+1}}\abs{f(x-\delta_tc)}\frac{dt}t=\big(\abs f*\mu^c_{2^k}\big)(x)\le\sup_{s>0}\big(\abs f*\mu^c_s\big)(x)$, and the supremum is the maximal operator $M_{c}$ of \cite[(7.4)]{RS2}.
Their Lemma~7.2 (which uses their Lemma~6.1 and Theorem~3.2) gives $\norm{M_cf}_q\le C\norm f_q$ for $1<q\le\infty$, for exponents of any sign provided they are distinct and nonzero, which is our situation, with a constant independent of $c$ (the bound is invariant under the diagonal rescalings $x_j\mapsto\rho_jx_j$, which commute with $\delta_t$ and act transitively on the points with all coordinates nonzero; if some coordinates of $c$ vanish, one works in the coordinates where $c_j\ne0$ \cite[proof of Lemma~7.2]{RS2}).
\end{proof}

\begin{lem}\label{lem:weighted}
Let $b\in\Delta_\rho(\R_+)$, $\rho>1$ and $q>\rho'$. Then
$\norm{\sup_k\int_{2^k}^{2^{k+1}}\abs{f(x-\delta_tc)}\abs{b(t)}\frac{dt}t}_q\le C\norm b_{\Delta_\rho}\norm f_q$,
with $C$ independent of $c$.
\end{lem}

\begin{proof}
By H\"older's inequality, $\int_{2^k}^{2^{k+1}}\abs{b}\abs{f(x-\delta_tc)}\frac{dt}t\le C\norm b_{\Delta_\rho}
\big(\int_{2^k}^{2^{k+1}}\abs{f(x-\delta_tc)}^{\rho'}\frac{dt}t\big)^{1/\rho'}$, so the supremum is bounded by
$C\norm b_{\Delta_\rho}\big(M_c(\abs f^{\rho'})\big)^{1/\rho'}$ with $M_c$ as in Lemma~\ref{lem:monomial}. Since
$q/\rho'>1$ the claim follows from Lemma~\ref{lem:monomial}.
\end{proof}

By a \emph{homogeneous mapping} we mean $\Psi(y)=\delta_{\abs y}\psi(y')$ with $\psi:\Sph\to\R^m$ measurable.
For $\Omega\in L^1(\Sph)$ and $h\in\Delta_\gamma$ let $\sigma_k^\Psi$ be defined as in \S\ref{sec:setting}.

\begin{prop}[{\cite{FP SUB}}]\label{prop:vv}
Let $1<\gamma\le2$, $p_0$ as in \eqref{eq:p0}, and $p'_0<p<p_0$. There is $C=C(p,m,d,\gamma)$ such that for all
homogeneous mappings $\Psi$, all $\Omega\in L^1(\Sph)$, $h\in\Delta_\gamma$ and all $\{g_k\}$,
\[
 \Big\|\Big(\sum_k\abs{\sigma^\Psi_k*g_k}^2\Big)^{1/2}\Big\|_p\le C\norm h_{\Delta_\gamma}\norm\Omega_1
 \Big\|\Big(\sum_k\abs{g_k}^2\Big)^{1/2}\Big\|_p .
\]
\end{prop}

\begin{proof}
This is the argument of Fan--Pan \cite[Theorem~7.5]{FP SUB}, with their Lemma~7.2 (Stein's maximal function along polynomial curves in $t$) replaced by Lemma~\ref{lem:weighted}, since $t\mapsto\delta_t\psi(y')$ has real exponents of either sign. 
The family $\{\sigma^\Psi_k\}$ has the same form for $-\Psi$, and the adjoint of $g\mapsto\sigma_k^\Psi*g$ is
$g\mapsto\tilde\sigma_k^\Psi*g$ with $\tilde\sigma$ the reflection of $\sigma$, which belongs to $-\Psi$. By duality
it is enough to take $2<p<p_0$. Let $q=(p/2)'$ and let $f\ge0$ with $\norm f_q=1$ attain
$\norm{\sum_k\abs{\sigma_k*g_k}^2}_{p/2}=\int\sum_k\abs{\sigma_k*g_k}^2f$. By the Cauchy--Schwarz inequality with respect to the measure
$\abs\Omega\,d\sigma\,dt/t$ on $\Sph\times[2^k,2^{k+1})$, writing $\abs h=\abs h^{\gamma/2}\abs h^{1-\gamma/2}$,
\[
 \abs{\sigma_k*g_k(x)}^2\le C\norm\Omega_1\norm h_{\Delta_\gamma}^\gamma
 \int_{2^k}^{2^{k+1}}\!\!\int_{\Sph}\abs{g_k(x-\delta_t\psi(y'))}^2\abs{\Omega(y')}\abs{h(t)}^{2-\gamma}d\sigma\frac{dt}t .
\]
Hence
\[
 \int\sum_k\abs{\sigma_k*g_k}^2f\le C\norm\Omega_1\norm h^\gamma_{\Delta_\gamma}\int\sum_k\abs{g_k(x)}^2\,\widetilde Mf(x)\,dx,
\]
where $\widetilde Mf(x)=\sup_k\int_{\Sph}\abs{\Omega(y')}\int_{2^k}^{2^{k+1}}f(x+\delta_t\psi(y'))\abs{h}^{2-\gamma}\frac{dt}t\,d\sigma$.
Since $\abs h^{2-\gamma}\in\Delta_{\gamma/(2-\gamma)}$ with norm $\norm h_{\Delta_\gamma}^{2-\gamma}$ (for $\gamma=2$ the weight is $1$), and
$q=(p/2)'>(\gamma/(2-\gamma))'$ exactly when $p<p_0$, Minkowski's inequality (the supremum is moved inside the $y'$-integral) and
Lemma~\ref{lem:weighted} give $\norm{\widetilde Mf}_q\le C\norm\Omega_1\norm h_{\Delta_\gamma}^{2-\gamma}$.
H\"older's inequality finishes the proof.
\end{proof}

\subsection{The class $\mathcal F$ and the decomposition lemma}\label{sec:class}

Following Pan \cite[Section~4]{Pan}, we organize the proof through a class of sequences of measures. The point of this organization is that the inductive passage from one mapping in the chain to the next is carried out once, in Lemma~\ref{lem:decomp} and Corollary~\ref{cor:chain}; each step of the chain then only has to supply the mass bound, a decay estimate, a difference estimate and the vector-valued inequality (c). Pan's class uses boundedness of $\tau^*$ on $L^q$ in place of (c); since $\abs h$-weighted maximal functions are bounded only for $q>\gamma'$ (Lemma~\ref{lem:weighted}), we use (c) directly, which is what Lemma~\ref{lem:DRdF} requires (cf.\ \cite[(8) and Lemma~2.1]{Pan}).

\begin{defn}\label{def:F}
For $p_1\in(2,\infty)$ and $A\ge1$ let $\mathcal F(p_1,A)$ be the set of sequences $\{\tau_k\}_{k\in\Z}$ of finite
Borel measures on $\R^m$ such that
\begin{enumerate}
\item[(a)] $\norm{\tau_k}\le A$;
\item[(b)] there are $a\in(0,\infty)\setminus\{1\}$, $\theta>0$, ${\tilde{m}}\in\N$ and a nonzero linear $L:\R^m\to\R^{\tilde{m}}$ with
$\abs{\ft{\tau_k}(\xi)}\le A\min\{a^k\abs{L\xi},(a^k\abs{L\xi})^{-\theta}\}$;
\item[(c)] $\big\|(\sum_k\abs{\tau_k*g_k}^2)^{1/2}\big\|_{p_1}\le A\big\|(\sum_k\abs{g_k}^2)^{1/2}\big\|_{p_1}$.
\end{enumerate}
\end{defn}

By Lemma~\ref{lem:DRdF}, every $\{\tau_k\}\in\mathcal F(p_1,A)$ satisfies, for $p_1'<p<p_1$,
\begin{equation}\label{eq:F-bound}
 \Big\|\sum_{k\in F}\tau_k*f\Big\|_p\le C\norm f_p\qquad\text{uniformly in finite }F\subset\Z .
\end{equation}

\begin{lem}\label{lem:smooth}
Let $L:\R^m\to\R^{\tilde{m}}$ be nonzero linear, $s=\operatorname{rank}L$, $a\in(0,\infty)\setminus\{1\}$. There are nonsingular linear  transformations
$G_1$ and $G_2$, depending only on $L$, such that $\abs{G_2\pi_sG_1\xi}\le\abs{L\xi}\le {\tilde{m}}\abs{G_2\pi_sG_1\xi}$.
Let $G$ be given as in the notation of \cite[Lemma~2.2]{Pan}.
Let $\phi\in C_0^\infty(\R^s)$ be any function with $\phi\ge0$ and $\int\phi=1$, and put $\phi_k(u)=a^{-sk}\phi(u/a^k)$.
For a finite measure $\mu$ on $\R^m$ let $S_k\mu$ be the measure given by
\[
 \int f\,d(S_k\mu)=\int_{\R^s}\Big(\int f(G^t(u,0)+y)\,d\mu(y)\Big)\phi_k(u)\,du,
\]
and for a sequence $\{\tau_k\}$ put $\omega_k=S_k\tau_k$. Then
$\ft{\omega_k}(\xi)=\hat\phi(a^k\pi_sG\xi)\ft{\tau_k}(\xi)$, $\norm{\omega_k}\le\norm{\tau_k}$.
Moreover, if $\{\tau_k\}$ satisfies (c) with constant $A$, then $\{\omega_k\}$
satisfies (c) with constant $CA$, where $C=C(p_1,m)$.
\end{lem}

\begin{proof}
The Fourier identity and the mass bound are as in \cite[proof of Lemma~2.2]{Pan}. Moreover
$\omega_k*g=\nu_k*(\tau_k*g)$ where $\nu_k$ has density $\phi_k$ along the $s$-dimensional subspace $G^t(\R^s\times\{0\})$, so
$\abs{\omega_k*g_k}\le C M^{(s)}(\abs{\tau_k*g_k})$ with $M^{(s)}$ the (rotated) $s$-dimensional Hardy--Littlewood maximal
operator, which dominates all dilates of $\phi$. The Fefferman--Stein vector-valued maximal inequality
$\norm{(\sum_k(M^{(s)}F_k)^2)^{1/2}}_{p_1}\le C\norm{(\sum_kF_k^2)^{1/2}}_{p_1}$ then gives the claim.
\end{proof}

\begin{lem}\label{lem:decomp}
Let $L:\R^m\to\R^{\tilde{m}}$ be nonzero linear, $a\in(0,\infty)\setminus\{1\}$, $\theta>0$, $A\ge1$, $p_1>2$. Let $\{\sigma_k\}$ and
$\{\gamma_k\}$ be sequences of measures with
\begin{enumerate}
\item[(i)] $\norm{\sigma_k},\norm{\gamma_k}\le A$;
\item[(ii)] $\abs{\ft{\sigma_k}(\xi)-\ft{\gamma_k}(\xi)}\le Aa^k\abs{L\xi}$;
\item[(iii)] $\abs{\ft{\sigma_k}(\xi)}\le A(a^k\abs{L\xi})^{-\theta}$;
\item[(iv)] $\{\sigma_k\}$ satisfies (c) of Definition~\ref{def:F} with constant $A$;
\item[(v)] $\gamma_k=\sum_{l=1}^{N}\tau_k^{(l)}$ with $\{\tau^{(l)}\}\in\mathcal F(p_1,A)$ for each $l$ (and $\gamma=0$ if $N=0$).
\end{enumerate}
Then $\sigma_k=\sum_{l=1}^{N+1}\tilde\tau_k^{(l)}$ with $\{\tilde\tau^{(l)}\}\in\mathcal F(p_1,A')$, where $A'$ depends only on
$A,N,m,p_1$.
\end{lem}

\begin{proof}
With $S_k$ as in Lemma~\ref{lem:smooth}, put $\tilde\tau^{(l)}_k=S_k\tau^{(l)}_k$ for $l\le N$, and
$\tilde\tau^{(N+1)}_k=\sigma_k-\sum_{l\le N}\tilde\tau^{(l)}_k=\sigma_k-\eta_k$, where $\eta_k=S_k\gamma_k$.
For $l\le N$: $\abs{\ft{\tilde\tau^{(l)}_k}}=\abs{\hat\phi(a^k\pi_sG\xi)}\abs{\ft{\tau^{(l)}_k}}\le\abs{\ft{\tau^{(l)}_k}}$, so (a),(b) hold with the
\emph{same} $(a,\theta,L)$ as $\tau^{(l)}$, and (c) holds by Lemma~\ref{lem:smooth}. For $l=N+1$:
\[
 \abs{\ft{\tilde\tau^{(N+1)}_k}}\le\abs{\ft{\sigma_k}-\ft{\gamma_k}}+\abs{\ft{\gamma_k}}\,\abs{1-\hat\phi(a^k\pi_sG\xi)}\lesssim a^k\abs{L\xi},
\]
\[
 \abs{\ft{\tilde\tau^{(N+1)}_k}}\le\abs{\ft{\sigma_k}}+\norm{\gamma_k}\abs{\hat\phi(a^k\pi_sG\xi)}\lesssim(a^k\abs{L\xi})^{-\theta},
\]
where we used $\abs{\pi_sG\xi}\approx\abs{L\xi}$ and the rapid decay of $\hat\phi$. Property (c) for $\tilde\tau^{(N+1)}$ follows from (iv),
from (c) for the $\tilde\tau^{(l)}$, and Minkowski's inequality in $\ell^2$.
\end{proof}

\begin{cor}\label{cor:chain}
Let $\sigma^{(0)}_k=0$ and let $\sigma^{(1)},\dots,\sigma^{(N)}$ be sequences of measures, each satisfying (a) and (c) with
constant $A$. Suppose that for each $s=1,\dots,N$ there are $(a_s,\theta_s,L_s)$ as in Definition~\ref{def:F} with
\[
 \abs{\ft{\sigma^{(s)}_k}-\ft{\sigma^{(s-1)}_k}}\le Aa_s^k\abs{L_s\xi},\qquad \abs{\ft{\sigma^{(s)}_k}}\le A(a_s^k\abs{L_s\xi})^{-\theta_s}.
\]
Then $\sigma^{(N)}$ is a sum of $N$ sequences in $\mathcal F(p_1,A')$, $A'=A'(A,N,m,p_1)$. In particular, for $p_1'<p<p_1$,
\[
 \Big\|\sum_{k\in F}\sigma^{(N)}_k*f\Big\|_p\le C\norm f_p\qquad\text{uniformly in }F\subset\Z,
\]
where $C$ depends on $p,p_1,m,A,N$ and on $\max_s\theta_s^{-1}$, $\{a_s\}$ but not on $L_1,\dots,L_N$.
\end{cor}

\begin{proof}
Apply Lemma~\ref{lem:decomp} successively to $(\sigma,\gamma)=(\sigma^{(s)},\sigma^{(s-1)})$, $s=1,\dots,N$, and then use \eqref{eq:F-bound}.
\end{proof}

\subsection{Fourier estimates}\label{sec:fourier}

For each group $u$ let $V^u=\operatorname{span}\{\Phi_j|_{\Sph}:d_j=e_u\}$, $V^u_0=V^u+\R$, fix a norm on $V^u_0$, and define the
linear maps
\[
 \mathcal L_u:\R^m\to V_0^u,\qquad \mathcal L_u\xi=\xi^u\cdot\Phi^u-\int_{\Sph}\xi^u\cdot\Phi^u\,d\sigma .
\]
Then $\mathcal L_u\xi=0$ exactly when $\xi^u\cdot\Phi^u$ is constant on $\Sph$; these are the directions in which the
phase has no angular oscillation. Let $\delta_u=\delta(V^u)$ be given by Lemma~\ref{lem:sublevel}, and put
\begin{equation}\label{eq:epsA}
 \varepsilon_A=\min\Big\{\frac1\lambda,\ \frac12\min_u\delta_u\Big\},\qquad M=\lceil(n-1)/\varepsilon_A\rceil,\qquad
 \varepsilon_B=\min\Big\{\frac1\lambda,\frac1{2M}\Big\}.
\end{equation}
Throughout this section $1<\gamma\le2$, $\norm h_{\Delta_\gamma}=1$, $\Omega\in L^2(\Sph)$, and $\Psi=\delta_{\abs y}\psi(y')$ is a
homogeneous mapping.

\begin{prop}\label{prop:analytic}
Suppose the $u$-th group of $\psi$ equals $\Phi^u$ (the other groups are arbitrary). Then
\[
 \abs{\ft{\sigma^\Psi_k}(\xi)}\le C\,\norm\Omega_1^{1-2/\gamma'}\norm\Omega_2^{2/\gamma'}\,\big(2^{ke_u}\norm{\mathcal L_u\xi}\big)^{-\varepsilon_A/\gamma'} .
\]
\end{prop}

\begin{proof}
By H\"older's inequality in $t$ and $\int_{2^k}^{2^{k+1}}\abs h^\gamma\frac{dt}t\le C\norm h_{\Delta_\gamma}^\gamma$,
\[
 \abs{\ft{\sigma_k}(\xi)}\le C\Big(\int_{2^k}^{2^{k+1}}\abs{I(t)}^{\gamma'}\frac{dt}t\Big)^{1/\gamma'},\qquad
 I(t)=\int_{\Sph}\Omega(y')e^{-i\xi\cdot\delta_t\psi(y')}d\sigma(y') .
\]
Since $\gamma'\ge2$ and $\abs I\le\norm\Omega_1$, $\abs I^{\gamma'}\le\norm\Omega_1^{\gamma'-2}\abs I^2$. Expanding the square,
\[
 \int_{2^k}^{2^{k+1}}\abs I^2\frac{dt}t=\iint\Omega(y')\overline{\Omega(z')}\int_{2^k}^{2^{k+1}}e^{-i\sum_lt^{e_l}\xi^l\cdot(\psi^l(y')-\psi^l(z'))}\frac{dt}t\,d\sigma d\sigma .
\]
By Lemma~\ref{lem:RS} with $e_u$ distinguished, the inner integral is at most $C(2^{ke_u}\abs{\xi^u\cdot(\Phi^u(y')-\Phi^u(z'))})^{-\varepsilon_A}$
(we used $\varepsilon_A\le1/\lambda$ and the trivial bound $\le\log2$); the other groups play no role. By Cauchy--Schwarz,
\[
 \int_{2^k}^{2^{k+1}}\abs I^2\frac{dt}t\le C2^{-ke_u\varepsilon_A}\norm\Omega_2^2\Big(\iint\abs{g(y')-g(z')}^{-2\varepsilon_A}d\sigma d\sigma\Big)^{1/2},\quad g=\xi^u\cdot\Phi^u\in V^u .
\]
Taking $z=g(z')$ in Lemma~\ref{lem:sublevel} (with $\kappa=2\varepsilon_A\le\delta_u$), the double integral is at most $C\norm{g-\bar g}^{-2\varepsilon_A}
=C\norm{\mathcal L_u\xi}^{-2\varepsilon_A}$. Collecting the exponents gives the claim.
\end{proof}

\begin{prop}\label{prop:poly}
Let $0<r<1/4$, $1\le q\le M$, and suppose $\Omega$ is supported in $\{y':\abs{\tilde y'}<r\}$ with $\norm\Omega_\infty\le r^{-(n-1)}$
(here $\tilde y'=(y'_1,\dots,y'_{n-1})$). Suppose the $u$-th group of $\psi$ is $P(\tilde y')$, where $P:\R^{n-1}\to\R^{o_u}$ is a
polynomial of degree $q$ with homogeneous top part $H_q(\tilde y')=\sum_{\abs\beta=q}a_\beta\tilde y'^\beta$, and put $\mathcal L^{(q)}\xi=(\xi^u\cdot a_\beta)_{\abs\beta=q}$.
Then
\[
 \abs{\ft{\sigma^\Psi_k}(\xi)}\le C\big(2^{ke_u}r^q\abs{\mathcal L^{(q)}\xi}\big)^{-\varepsilon_B/\gamma'} .
\]
\end{prop}

\begin{proof}
Proceed as in the previous proof up to
\[
 \int_{2^k}^{2^{k+1}}\abs I^2\frac{dt}t\le C\iint\abs{\Omega(y')}\abs{\Omega(z')}\big(2^{ke_u}\abs{R(\tilde y')-R(\tilde z')}\big)^{-\varepsilon_B}d\sigma d\sigma,\qquad R=\xi^u\cdot P,
\]
and $\norm\Omega_1\le C$. The polynomial $R$ has degree $q$ and top part $\xi^u\cdot H_q$ with coefficient norm $\abs{\mathcal L^{(q)}\xi}$.
Rotate the variables in $\R^{n-1}$ (Lemma~\ref{lem:poly}) so that the coefficient of $\tilde y_1'^q$ is $\ge c\abs{\mathcal L^{(q)}\xi}$. Since $\abs{\Omega}\le r^{-(n-1)}$ is supported in a cube of side $2r$, applying
Lemma~\ref{lem:poly} (with $\kappa=\varepsilon_B<1/q$) in the variable $\tilde y_1'$ for fixed other variables and fixed $\tilde z'$, we get
\[ 
\iint\abs{\Omega(y')}\abs{\Omega(z')}\abs{R(\tilde y')-R(\tilde z')}^{-\varepsilon_B}d\sigma d\sigma
\le C\,r^{-2(n-1)}\,r^{2(n-1)}\,\big(r^q\abs{\mathcal L^{(q)}\xi}\big)^{-\varepsilon_B}.
\]
(The coordinate change from $y'$ to $\tilde y'$ has Jacobian comparable to $1$ on $\abs{\tilde y'}<1/4$.) The claim follows.
\end{proof}

\begin{lem}\label{lem:cancel}
Let $\Psi,\Psi'$ be homogeneous mappings with $\psi,\psi'$ differing only in the $u$-th group, and suppose
$\abs{\xi^u\cdot(\psi^u-\psi'^u)(y')}\le E(\xi)$ on the support of $\Omega$. Then
$\abs{\ft{\sigma^\Psi_k}-\ft{\sigma^{\Psi'}_k}}\le C\norm\Omega_1\,2^{ke_u}E(\xi)$.
\end{lem}

\begin{proof}
$\abs{e^{-ia}-e^{-ib}}\le\abs{a-b}$, $\abs{\xi\cdot\delta_t(\psi-\psi')}=t^{e_u}\abs{\xi^u\cdot(\psi^u-\psi'^u)}\le2^{\abs{e_u}}2^{ke_u}E(\xi)$ for $t\in[2^k,2^{k+1})$,
and $\int_{2^k}^{2^{k+1}}\abs h\frac{dt}t\le C\norm h_{\Delta_\gamma}$.
\end{proof}

\subsection{Proof of Theorem~\ref{thm:main}}\label{sec:proof}

By Remark~\ref{rem:reduction} we assume $1<\gamma\le2$ and $\norm h_{\Delta_\gamma}=1$. Fix $p$ with $\abs{1/p-1/2}<1/\gamma'$, and
choose $p_1\in(2,p_0)$ with $p_1'<p<p_1$; this is possible exactly because $\max\{p,p'\}<p_0$.

\subsubsection*{Reduction to atoms}
Let $a(\cdot)$ be an $H^1$ atom on $\Sph$, i.e. $\operatorname{supp}a\subset D(z_0,r)=\{y\in\Sph:\abs{y-z_0}<r\}$,
$\norm a_\infty\le r^{-(n-1)}$ and $\int a\,d\sigma=0$, with $r\in(0,2]$. By Lemma 2.1, 
it suffices to prove
\begin{equation}\label{eq:atom}
 \Big\|\sum_{k\in F}\sigma^{a,h,\Phi}_k*f\Big\|_p\le C\norm f_p
\end{equation}
for every such atom $a$, with $C$ independent of $a$ and of $F$. 

Replacing $\Phi,a$ by $\Phi\circ U,a\circ U$ for a rotation $U$
(which leaves $\sigma_k$ unchanged), we may assume $z_0=e=(0,\dots,0,1)$ when $r<1/4$. All constants below are uniform in $U\in SO(n)$ by compactness.

\subsubsection*{Large atoms: $1/4\le r\le2$}
Then $\norm a_1\le C$ and $\norm a_2\le C$. Define $\Psi'_u$ ($0\le u\le\lambda$) as the homogeneous mapping whose groups $1,\dots,u$ are $\Phi^1,\dots,\Phi^u$ and whose groups
$j>u$ are the constant vectors $\int_{\Sph}\Phi^j\,d\sigma$. Then $\Psi'_\lambda=\Phi$, and $\Psi'_0$ depends only on $\abs y$, so
$\sigma^{\Psi'_0}_k=0$ because $\int a=0$. Put $\sigma^{(s)}=\sigma^{\Psi'_s}$, skipping $s$ with $\Psi'_s=\Psi'_{s-1}$.
For the $s$-th step:
\begin{itemize}
\item decay: Proposition~\ref{prop:analytic} with $L_s=\mathcal L_s$, $a_s=2^{e_s}$, $\theta_s=\varepsilon_A/\gamma'$;
\item cancellation: the two mappings differ in group $s$, by $\xi^s\cdot(\Phi^s-\int\Phi^s)=\mathcal L_s\xi$ (as a function), so Lemma~\ref{lem:cancel} applies with $E=\norm{\mathcal L_s\xi}_\infty\le C\norm{\mathcal L_s\xi}$;
\item property (c): Proposition~\ref{prop:vv}, since every $\Psi'_s$ is a homogeneous mapping.
\end{itemize}
Corollary~\ref{cor:chain} gives \eqref{eq:atom}.

\subsubsection*{Small atoms: $0<r<1/4$}
Let $\psi(\tilde u)=(\tilde u,\sqrt{1-\abs{\tilde u}^2})$ for $\abs{\tilde u}<1/2$ and $\tilde y'=(y'_1,\dots,y'_{n-1})$. For each group $u$ let
$a^u_\beta=\partial^\beta(\Phi^u\circ\psi)(0)/\beta!\in\R^{o_u}$, $P^u_q(\tilde u)=\sum_{\abs\beta\le q}a^u_\beta\tilde u^\beta$, so $P^u_0=\Phi^u(e)$, and
for $q\ge1$ let $H^u_q$ be the homogeneous part of degree $q$ and $\mathcal L^u_q\xi=(\xi^u\cdot a^u_\beta)_{\abs\beta=q}$. For
$1\le u\le\lambda+1$ and $0\le q\le M$ let $\Psi_{u,q}$ be the homogeneous mapping whose groups are
\[
 \Phi^j\ (j<u),\qquad P^u_q(\tilde y')\ (j=u),\qquad \Phi^j(e)\ (j>u).
\]
(For $u=\lambda+1$ there is no group $u$, and $\Psi_{\lambda+1,0}=\Phi$.) Order the mappings as
\[
 \Psi_{1,0},\Psi_{1,1},\dots,\Psi_{1,M},\ \Psi_{2,0},\Psi_{2,1},\dots,\Psi_{2,M},\ \dots,\ \Psi_{\lambda,M},\ \Psi_{\lambda+1,0}=\Phi,
\]
and discard any term equal to its predecessor. Note that $\Psi_{1,0}=\delta_{\abs y}(\Phi_j(e))_j$ depends only on $\abs y$, so $\sigma_k^{\Psi_{1,0}}=0$.
The number of steps is at most $\lambda(M+1)+1$. The constant parts $\Phi^j(e)$ are carried along in every mapping and
\emph{never} need to decay; this is what makes the constants (radial directions) harmless.

\emph{Step $\Psi_{u,q-1}\to\Psi_{u,q}$ ($1\le q\le M$).} The mappings differ only in group $u$, by $H^u_q(\tilde y')$, and $\abs{\xi^u\cdot H^u_q(\tilde y')}\le C r^q\abs{\mathcal L^u_q\xi}$
on the support of $a$ (because $\abs{\tilde y'}<r$). If $\mathcal L^u_q=0$ the two mappings coincide. Otherwise:
cancellation by Lemma~\ref{lem:cancel} with $E=Cr^q\abs{\mathcal L^u_q\xi}$, and decay of $\sigma^{\Psi_{u,q}}$ by Proposition~\ref{prop:poly}; so we take
$L=r^q\mathcal L^u_q$, $a=2^{e_u}$, $\theta=\varepsilon_B/\gamma'$.

\emph{Step $\Psi_{u,M}\to\Psi_{u+1,0}$.} The mappings differ only in group $u$: $P^u_M$ versus $\Phi^u$. For $g=\xi^u\cdot\Phi^u$, Taylor's formula applied to $g-\bar g$
(the constant $\bar g$ is reproduced exactly by $P_M^u$) gives, on $\abs{\tilde y'}<r<1/4$,
\[
 \abs{g-T^{(M)}g}=\abs{(g-\bar g)-T^{(M)}(g-\bar g)}\le Cr^{M+1}\norm{g-\bar g}_{C^{M+1}(\Sph)}\le Cr^{M+1}\norm{\mathcal L_u\xi},
\]
by equivalence of norms on the finite-dimensional space $V_0^u$. Since $M+1\ge(n-1)/\varepsilon_A$ and $r<1$, $r^{M+1}\le r^{(n-1)/\varepsilon_A}$. Lemma~\ref{lem:cancel}
gives the cancellation estimate with $L=r^{(n-1)/\varepsilon_A}\mathcal L_u$. For decay, $\Psi_{u+1,0}$ has $u$-th group $\Phi^u$ and
$\norm a_1\le C$, $\norm a_2\le Cr^{-(n-1)/2}$, so Proposition~\ref{prop:analytic} gives
\[
 \abs{\ft{\sigma_k}}\le Cr^{-(n-1)/\gamma'}\big(2^{ke_u}\norm{\mathcal L_u\xi}\big)^{-\varepsilon_A/\gamma'}=C\big(2^{ke_u}r^{(n-1)/\varepsilon_A}\norm{\mathcal L_u\xi}\big)^{-\varepsilon_A/\gamma'} .
\]
(When $\mathcal L_u=0$ the two mappings coincide and the step is discarded.)

\emph{Property (c).} Every $\Psi_{u,q}$ is a homogeneous mapping, so Proposition~\ref{prop:vv} applies with $\norm a_1\le C$ and $p_1\in(2,p_0)$.

All hypotheses of Corollary~\ref{cor:chain} hold with constants independent of $r$, of the rotation, and of the atom. This proves \eqref{eq:atom}
for small atoms.

\subsubsection*{Conclusion and well-definedness of $T$}
For an atom, the decomposition in Corollary~\ref{cor:chain} writes $\sigma_k=\sum_{l\le N}\tilde\tau^{(l)}_k$ with $N\le\lambda(M+1)+1$ and
$\{\tilde\tau^{(l)}\}\in\mathcal F(p_1,A')$. By (b),
\[
 \sup_\xi\sum_{k\in\Z}\abs{\ft{\tilde\tau^{(l)}_k}(\xi)}\le C\sup_{x>0}\sum_k\min\{a^kx,(a^kx)^{-\theta}\}<\infty ,
\]
and $\ft{\tilde\tau^{(l)}_k}(\xi)=0$ for $L\xi=0$. So $\sum_k\ft{\sigma_k}(\xi)$ converges absolutely for every $\xi$, with a bound uniform in the atom.
Summing over the atoms of $\Omega$ ($\sum\abs{c_j}<\infty$), $m(\xi)=\sum_k\ft{\sigma_k}(\xi)$ is a bounded function and the symmetric partial sums converge boundedly to
it; thus $Tf=\mathcal F^{-1}(m\hat f)$ is well defined in $\mathcal S'$ for $f\in\mathcal S$, and for every finite $F\subset\Z$ and $\Omega=\sum c_ja_j$,
Minkowski's inequality together with \eqref{eq:atom} gives
\[
 \Big\|\sum_{k\in F}\sigma_k*f\Big\|_p\le\sum_j\abs{c_j}\Big\|\sum_{k\in F}\sigma_k^{a_j}*f\Big\|_p\le C\norm\Omega_{H^1}\norm f_p .
\]
Letting $F\uparrow\Z$ gives the theorem. \qed

\subsection{The maximal truncated operator}\label{sec:maxtrunc}

Throughout this section $h\in\Delta_\gamma(\R_+)$ for every $\gamma\in(1,\infty)$. Fix $p\in(1,\infty)$ and put $\rho=p'+1>2$. Since $\Delta_\rho\subset\Delta_2$ with $\norm h_{\Delta_2}\le\norm h_{\Delta_\rho}$,
we may apply the results of \S\ref{sec:proof} with $\gamma=2$ (so $p_0=\infty$), and by linearity in $h$ we assume $\norm h_{\Delta_\rho}=1$. Let $p_1=\max\{p,p'\}+1$, so that $p_1>2$ and $p_1'<p<p_1$. By the
atomic decomposition and $T^*_\Omega f\le\sum_j\abs{c_j}T^*_{a_j}f$ it suffices to treat $\Omega=a$ an atom, with constants independent of $a$.
For $k\in\Z$ and $s\in[1,2]$ let $\rho^{(s)}_k$ be the restriction of $\sigma_k$ to $\{2^ks\le\abs y<2^{k+1}\}$, so $\rho_k^{(1)}=\sigma_k$, and put
\[
 S_kf=\sum_{j\ge k}\sigma_j*f,\qquad S^*f=\sup_{k}\abs{S_kf},\qquad Pf=\sup_{k\in\Z,\ s\in[1,2]}\abs{\rho_k^{(s)}*f}.
\]
(By the end of \S\ref{sec:proof}, $\sum_{j\ge k}\ft{\sigma_j}$ is a bounded function, so $S_kf\in\mathcal S'$ is defined for $f\in\mathcal S$.)

\begin{lem}\label{lem:reduce}
For $f\in\mathcal S(\R^m)$ and a.e.\ $x$, $T^*f(x)\le2S^*f(x)+3Pf(x)$.
\end{lem}

\begin{proof}
Let $2^{k_1}s_1=\varepsilon<N=2^{k_2}s_2$ with $s_i\in[1,2)$. If $k_1=k_2$, then $T_{\varepsilon,N}f=\rho_{k_1}^{(s_1)}*f-\rho_{k_1}^{(s_2)}*f$, so $\abs{T_{\varepsilon,N}f}\le2Pf$.
If $k_1<k_2$, then
\[
 T_{\varepsilon,N}f=\rho_{k_1}^{(s_1)}*f+\big(S_{k_1+1}f-S_{k_2}f\big)+\big(\sigma_{k_2}-\rho_{k_2}^{(s_2)}\big)*f,
\]
and $\sigma_{k_2}=\rho_{k_2}^{(1)}$. Hence $\abs{T_{\varepsilon,N}f}\le2S^*f+3Pf$.
\end{proof}

\subsubsection{The tail maximal function}

\begin{prop}\label{prop:tail}
Let $\{\tau_k\}\in\mathcal F(p_1,A)$. For $p_1'<p<p_1$ there is $C$, independent of the map $L$ in (b), such that
$\norm{\sup_k\abs{\sum_{j\ge k}\tau_j*f}}_p\le C\norm f_p$.
\end{prop}

\begin{proof}
Let $(a,\theta,L)$ be as in (b). First let $a>1$. Take $G,s,\phi$ and $\nu_k$ (with $\ft{\nu_k}(\xi)=\hat\phi(a^k\pi_sG\xi)$) as in Lemma~\ref{lem:smooth}, and write $\mathrm{Id}$ for the identity (Dirac mass). With $Sf=\sum_j\tau_j*f$, for each $k$
\[
 \sum_{j\ge k}\tau_j*f=\nu_k*(Sf)+\sum_{j\ge0}(\mathrm{Id}-\nu_k)*\tau_{k+j}*f-\sum_{j\ge1}\nu_k*\tau_{k-j}*f .
\]
Since $\abs{\nu_k*F}\le CM^{(s)}F$ in suitable coordinates (as in Lemma~\ref{lem:smooth}) and $Sf\in L^p$ by Lemma~\ref{lem:DRdF}, the first term is bounded in $L^p$,
uniformly in $k$. For the rest let $\mu_{kj}=(\mathrm{Id}-\nu_k)*\tau_{k+j}$ ($j\ge0$), $\mu'_{kj}=\nu_k*\tau_{k-j}$ ($j\ge1$), and
\[
 G_jf=\Big(\sum_k\abs{\mu_{kj}*f}^2\Big)^{1/2},\quad G'_jf=\Big(\sum_k\abs{\mu'_{kj}*f}^2\Big)^{1/2},
\]
so that $\sup_k\abs{\sum_{j\ge k}\tau_j*f}\le C\,M^{(s)}(Sf)+\sum_{j\ge0}G_jf+\sum_{j\ge1}G'_jf$. It remains to show
$\norm{G_jf}_p+\norm{G_j'f}_p\le Ca^{-c(p)j}\norm f_p$ with $c(p)>0$.

\emph{$L^2$ decay.} By Plancherel, $\norm{G_jf}_2^2=\int\sum_k\abs{1-\hat\phi(a^k\pi_sG\xi)}^2\abs{\ft{\tau_{k+j}}}^2\abs{\hat f}^2$. Put $x=a^k\abs{L\xi}$. If $x\ge1$ then
$\abs{\ft{\tau_{k+j}}}\le A(a^jx)^{-\theta}$; if $x<1$ then $\abs{1-\hat\phi}\lesssim x$ and $\abs{\ft{\tau_{k+j}}}\le A\min\{a^jx,(a^jx)^{-\theta}\}$.
Summing the squares over the geometric sequence of values of $x$ gives $\sum_k\abs{\ldots}^2\le Ca^{-2cj}$ with $c=c(\theta)>0$. The same argument,
using $\abs{\hat\phi(a^k\pi_sG\xi)}\lesssim\min\{1,x^{-N}\}$ and $\abs{\ft{\tau_{k-j}}}\le Aa^{-j}x$, handles $G'_j$.

\emph{Uniform $L^{p_*}$ bound.} For $p_*\in(p_1',p_1)$, $\{\tau_{k+j}\}_k\in\mathcal F(p_1,A)$ with $L$ replaced by $a^jL$ (the constants are unchanged), so
Lemma~\ref{lem:DRdF} gives $\norm{(\sum_k\abs{\tau_{k+j}*f}^2)^{1/2}}_{p_*}\le C\norm f_{p_*}$ uniformly in $j$. Moreover
$\abs{\nu_k*F}\le CM^{(s)}F$ and the Fefferman--Stein inequality give the same bound for $(\sum_k\abs{\nu_k*\tau_{k+j}*f}^2)^{1/2}$.
Hence $\norm{G_jf}_{p_*}\le C\norm f_{p_*}$, and likewise for $G'_j$, uniformly in $j$.

Interpolating (the maps $f\mapsto(\mu_{kj}*f)_k$ are linear, $\ell^2$-valued) between $L^2$ and $L^{p_*}$, with $p_*\in(p_1',p_1)$ chosen on the same side of $2$ as $p$ and beyond it, gives the decay for every $p\in(p_1',p_1)$.
For $a<1$ set $\tau'_k=\tau_{-k}$ and $b=1/a>1$; then $\sum_{j\ge k}\tau_j=S-\sum_{j'>-k}\tau'_{j'}$, so
$\sup_k\abs{\sum_{j\ge k}\tau_j*f}\le\abs{Sf}+\sup_{k'}\abs{\sum_{j'\ge k'}\tau'_{j'}*f}$, and the case $b>1$ applies.
\end{proof}

\subsubsection{The partial annuli}

\begin{lem}\label{lem:P}
Let $1<q<\infty$, $\rho>q'$, $\Omega\in L^1(\Sph)$ and $h\in\Delta_\rho(\R_+)$. Then $\norm{Pf}_q\le C\norm\Omega_1\norm h_{\Delta_\rho}\norm f_q$ with $C=C(q,\rho,m,d)$.
\end{lem}

\begin{proof}
Since $\rho_k^{(s)}$ is the restriction of $\sigma_k$ to a subset of $\{2^k\le\abs y<2^{k+1}\}$, polar coordinates give, for all $k$ and $s$,
\[
 \abs{\rho_k^{(s)}*f(x)}\le\int_{\Sph}\abs{\Omega(y')}\int_{2^k}^{2^{k+1}}\abs{h(t)}\,\abs{f(x-\delta_t\psi(y'))}\frac{dt}t\,d\sigma(y'),\qquad\psi=\Phi|_{\Sph}.
\]
Taking the supremum over $k$ and $s$ and applying Minkowski's inequality in $y'$, Lemma~\ref{lem:weighted} (with $c=\psi(y')$; its constant is independent of $c$) gives the claim.
\end{proof}

\subsubsection{Proof of Theorem~\ref{thm:max}}

By Lemma~\ref{lem:reduce}, $T^*f\le2S^*f+3Pf$. Lemma~\ref{lem:P} with $q=p$ bounds $P$, since $\rho=p'+1>p'$ and $\norm a_1\le C$. For $S^*$, \S\ref{sec:proof} (with $\gamma=2$) writes $\sigma_k=\sum_{l\le N}\tilde\tau^{(l)}_k$ with $\{\tilde\tau^{(l)}\}\in\mathcal F(p_1,A')$ and $N\le\lambda(M+1)+1$, so by Proposition~\ref{prop:tail}
\[
 \norm{S^*f}_p\le\sum_{l\le N}\Big\|\sup_k\Big|\sum_{j\ge k}\tilde\tau^{(l)}_j*f\Big|\Big\|_p\le C\norm f_p .
\]
Hence $\norm{T^*_af}_p\le C\norm f_p$ uniformly in the atom $a$, and summing over the atoms of $\Omega$ gives the theorem. \qed

\begin{rem}[Pointwise limits]\label{rem:pointwise}
Theorem~\ref{thm:max} gives the maximal inequality needed for almost-everywhere convergence of $T_{\varepsilon,N}f$ as $\varepsilon\to0$, $N\to\infty$, for $f\in L^p$, $1<p<\infty$, via the usual density argument.
\end{rem}

\begin{rem}[Uniform truncations and polynomial mappings]
The bound holds uniformly over finite sets $F\subset\Z$. Together with the method of descent of Stein
\cite[Ch.~XI, \S2.4]{ST3}, applied to the universal monomial map $y\mapsto(y^\alpha)_{1\le\abs\alpha\le D}$, this recovers
Theorem~1.1 of Fan--Pan \cite{FP SUB} for polynomial mappings, with bounds independent of the coefficients. 
The same argument applies to $T^*$: the truncation $\varepsilon<\abs y<N$ is on $y\in\R^n$ and is unaffected by the descent, so Theorem~\ref{thm:max} applied to the universal map yields the corresponding maximal inequality for polynomial mappings, with bounds independent of the coefficients.
\end{rem}

\vspace{.1in}

\noindent{\bf Statement on the use of AI.} \,
The authors take responsibility for the development of the proofs and their correctness and acknowledge the use of AI assistance in the preparation of this manuscript.

\end{document}